\documentclass[a4paper,12pt,oneside,reqno]{amsart}
\usepackage[a4paper,hmargin=1.8cm,top=2cm,bottom=2.5cm]{geometry}
\usepackage[T1]{fontenc}
\usepackage{lmodern}
\usepackage{amsmath,amssymb,amsthm,booktabs}
\usepackage[breaklinks,hidelinks]{hyperref}

\usepackage{txfonts}

\newtheorem{theorem}{Theorem}
\newtheorem{proposition}{Proposition}
\newtheorem{lemma}{Lemma}
\newcommand{\As}{\mathrm{As}}
\newcommand{\Bi}{\mathrm{Bicom}}
\newcommand{\Sh}{\mathrm{SAs}}
\newcommand{\Iv}{\mathrm{Inv}}
\newcommand{\Mag}{\mathrm{Mag}}
\newcommand{\Nov}{\mathrm{Nov}}

\title[Quadratic white products and free products]{White product and free product of binary quadratic operads}

\author[B. Sartayev]{Bauyrzhan Sartayev}
\address{Narxoz University, Almaty, Kazakhstan}
\address{Institute of Mathematics and Mathematical Modeling, Almaty, Kazakhstan}
\email{baurjai@gmail.com}

\author[V. Verbovskiy]{Viktor Verbovskiy}
\address{Institute of Mathematics and Mathematical Modeling, Almaty, Kazakhstan}
\address{Narxoz University, Almaty, Kazakhstan}
\email{verbovskiy@math.kz}

\keywords{Manin white product, free product of operads, polynomial identity, free algebra}
\subjclass[2020]{18M70, 17A30, 17A50}
\thanks{Corresponding author: Bauyrzhan Sartayev (baurjai@gmail.com)}

\begin{document}

\begin{abstract}
We classify pairs of reduced symmetric binary quadratic operads with finite-dimen\-sional spaces of generators whose quadratic white product is isomorphic to their free product. Over an algebraically closed field of characteristic zero, apart from the unit pair, there are exactly nine squares and two unordered pairs of nonisomorphic operads. We also describe the defining identities of the white squares of the associative, bicommutative, shift associative and invertive operads. In particular, we show that the white square of the invertive operad is not finitely presented.
\end{abstract}
\maketitle

\section{Introduction}

The Manin products were introduced for quadratic algebras in~\cite{Manin} and later extended to operads~\cite{GK,MV,Val}. Let $P$ and $Q$ be binary quadratic operads over a field $k$ of characteristic $0$. Following~\cite{KS}, we denote by $P\circ Q$ the suboperad of the Hadamard product $P\otimes Q$ generated by $P(2)\otimes Q(2)$, and by $P\circ_R Q$ the operad on the same generators defined by the relations of $P\circ Q$ in arity three. There is a natural surjective homomorphism
\[
    P\circ_R Q\longrightarrow P\circ Q,
\]
which, in general, is not an isomorphism. The relation between these products and the Hadamard product is studied in~\cite{DGK}, where $P\circ Q$ is called the Segre product.

The free product $P*Q$ is generated by the generators of $P$ and $Q$ and has no defining relations other than those of the two factors (see~\cite{S}). In this paper we study the relation between the white product and the free product of operads. We classify all pairs of reduced symmetric binary quadratic operads with finite-dimensional spaces of generators for which
\begin{equation}\label{eq:main}
    P*Q\simeq P\circ_R Q.
\end{equation}

Suppose that each of the operads $P,Q$ is generated by one binary operation without symmetry. For a $P$-algebra $A$ and a $Q$-algebra $B$, consider the following two operations on $A\otimes B$:
\begin{equation}\label{eq:tensor}
 (a\otimes u)\prec(b\otimes v)=ab\otimes uv,\qquad
 (a\otimes u)\succ(b\otimes v)=ab\otimes vu.
\end{equation}
If $A$ and $B$ are associative, then both operations are associative. Algebras with two associative multiplications were considered by Loday and Ronco~\cite{LR}. In contrast to compatible associative multiplications~\cite{Dots,Stroh} and double semigroups~\cite{BM}, the operations in~\eqref{eq:tensor} satisfy no additional mixed identities. This follows from the description of separable permutations~\cite{AAV,BBL}. Thus
\[
    \As\circ\As\simeq\As*\As.
\]

The situation is different for bicommutative algebras~\cite{DT,DIT}. Although the bicommutative identities for $\prec$ and $\succ$ give all relations in degree three, in degree four we have, for example,
\begin{equation}\label{eq:bicomexample}
    (a\prec b)\prec(c\prec d)=(a\prec b)\succ(c\prec d).
\end{equation}
This identity does not follow from the cubic identities. Hence the quadratic white product and the white product need not coincide, even when the former is isomorphic to the free product.

In Section~\ref{sec:classification}, we prove that the assignment of the generators of $P*Q$ to $\prec$ and $\succ$, respectively, gives an isomorphism~\eqref{eq:main} if and only if $P$ and $Q$ have the same defining relations and
\[
    P\in\{\Mag,\As,\Sh,\Bi,\Iv\},
\]
where $\Sh$, $\Bi$ and $\Iv$ are the operads of shift associative, bicommutative and invertive algebras, respectively. Among binary quadratic varieties with one multiplication, defined by equalities of monomials and closed under opposite multiplication, the condition that the square of every two-sided ideal is again an ideal implies $\dim P(3)\leq6$. The equality holds exactly for $\As, \Sh, \Bi,$ and $\Iv$. According to the results in~\cite{Dong, KS}, all four operads possess the Dong property and satisfy the relation $\Nov \circ P = \Nov \otimes P$. They are self-dual and admit a Lie-admissible structure; among them, only the operad $\As$ is a Koszul operad.

White products also arise in the study of identities for operations generated by differential algebras, as well as in the theory of dialgebras. The operations $a\,d(b)$ and $d(a)b$ on associative algebras equipped with a derivation define non-commutative Novikov algebras~\cite{SK}; a basis for the free algebra in this context is known~\cite{DSNov}. Identities for operations on differential perm algebras were investigated in~\cite{MSPerm}. Related results concerning varieties of initial dialgebras and their Koszul dual operads were obtained in~\cite{DMS}. Subvarieties of associative algebras and their corresponding noncommutative Novikov algebras were examined in~\cite{KSMalcev}.

In Section~\ref{sec:abstract}, we classify all pairs that satisfy relation~\eqref{eq:main}, without fixing the images of the generators. Over an algebraically closed field of characteristic zero, in addition to the pair consisting of the identity operads, there are exactly eleven solutions (up to isomorphism and permutation of the factors). Nine of these are squares of the form $(P, P)$. The remaining two are pairs of non-isomorphic operads:
\[
(A_p, A_{p^{-2}}),\qquad (S_p, S_{p^{-2}}),
\]
where $A_s$ and $S_s$ are defined, respectively, by the identities
\[
(ab)c=s\,a(bc),\qquad (ab)c=s\,b(ca),
\]
and $p$ is a primitive fifth root of unity. For operads generated by a single binary operation with no symmetry conditions, we also obtain a classification over an arbitrary field of characteristic zero. In Sections~\ref{sec:finite} and~\ref{sec:invertive}, we define the identities that specify the white squares of the five operads obtained in Section~\ref{sec:classification}. For the operads $\Mag$ and $\As$, the white square coincides with the free square. For the operads $\Bi$ and $\Sh$, in addition to the identities defining each of the multiplication operations, thirteen and sixteen identities of degree four are required, respectively. In both cases, no further identities are needed for higher degrees.

For the operad $\Iv$ (the invertive operad), we describe a multilinear basis for the free algebra and derive a formula for its dimension:
\[
\dim\Iv(n)=\frac{3^n-(-1)^n}{4}-\mathbf 1_{n\text{ is odd}},
\qquad n\ge2.
\]
Unlike the white squares of the other four operads, the operad $\Iv\circ\Iv$ is not finitely presented. We construct a complete irredundant system of binomial identities, which—up to permutations of the variables—includes five identities for each even degree $n \ge 4$, twenty-nine identities for degree five, and twelve identities for each odd degree $n \ge 7$, as well as cubic identities.

\section{Quadratic Relations of the White Product}\label{sec:classification}

Throughout the following, we assume that the field $k$ has characteristic zero and that the operads are symmetric and reduced, i.e., $P(0)=0$ and $P(1)=k\,\mathrm{id}$. We identify $P(n)$ with the multilinear part of the free $P$-algebra generated by elements $x_1, \ldots, x_n$. The symmetric group $S_n$ acts by permuting these elements, while partial composition corresponds to substitution. By an operad with a single multiplication, we mean an operad in which the elements $xy$ and $yx$ form a basis for its regular $S_2$-module of binary generators.

In the Hadamard product $(P\otimes Q)(n)=P(n)\otimes Q(n)$, substitution is performed within each factor. If each factor is equipped with a single multiplication, then the operations defined in~\eqref{eq:tensor}, along with their opposite operations, form a basis for the space $P(2)\otimes Q(2)$. Taking the operad $\mathrm{Perm}$ as one of the factors yields the operations characteristic of dialgebras~\cite{GubTrees}. The white product involving $\mathrm{Perm}$ also appears in the construction of derived brackets proposed by Uchino~\cite{Uch}.

For any word composed of the symbols $\prec$ and $\succ$, the first tensor factor preserves the order of inputs at each vertex. In the second factor, the order of the inputs is reversed at those vertices labeled with the symbol $\succ$. For example, the expression $(a\prec b)\succ c$ corresponds to the tensor $(ab)c \otimes c(ab)$. Conversely, two trees constructed on the same set of elements define a specific word if they coincide after forgetting the ordering of their branches. In this context, we place the symbol $\prec$ where the orderings of the inputs at the corresponding vertices match, and the symbol $\succ$ where they differ. If the defining relations of the factors are given as equalities of monomials, then the classes of such monomials form bases of the corresponding components. The tensor product of two such classes belongs to the space $P\circ Q$ if and only if these classes contain representatives corresponding to the same unordered labeled tree. For the methodology of calculating quadratic relations based on arbitrary presentations of the factors, see~\cite{GubK}.

\begin{theorem}\label{classification}
Let $P$ be a binary quadratic operad with a single multiplication operation, as defined above. Mapping the two generators of the operad $P*P$ to the operations $\prec$ and $\succ$ induces an isomorphism
\[
P*P\simeq P\circ_R P
\]
if and only if $P$ is defined by one of the presentations given in the following list:
\[
\begin{array}{cl}
\Mag & \text{no relations},\\
\As &(ab)c=a(bc),\\
\Sh &(ab)c=b(ca),\\
\Bi &(ab)c=(ac)b,\quad a(bc)=b(ac),\\
\Iv &(ab)c=(cb)a,\quad a(bc)=c(ba).
\end{array}
\]
\end{theorem}
\begin{proof}
Let $d = \dim P(3)$, and let $v_m$ be the class of a ternary word $m$. In the space $(P*P)(3)$, words composed of only one of the operations span a copy of $P(3)$. Furthermore, there are $2 \cdot 2 \cdot 3! = 24$ mixed words, which differ based on the placement of parentheses, the choice of the outer operation, and the order of the letters. Since all defining relations are pure (containing only one operation), these 24 words are linearly independent both from each other and from the two copies of $P(3)$. Consequently, $\dim(P*P)(3) = 2d + 24$.

Suppose that $P*P \simeq P \circ_R P$ for the given choice of generators. If $v_m = 0$, then by substituting $\prec$ at one vertex of the tree corresponding to $m$ and $\succ$ at the other, we obtain a mixed word that is non-zero in the free product, whereas its first tensor factor is equal to zero. Thus, all $v_m$ must be non-zero. Since the identities that hold in $P$ also hold for the operation $\prec$, the mapping $v_m \mapsto v_m \otimes v_m$ extends consistently to a linear mapping on $P(3)$.

Let us choose a basis $e_1, \dots, e_d$ of $P(3)$ among the classes $v_m$. Writing $v_m = \sum_i a_i e_i$, we obtain
\[
\sum_i a_i e_i \otimes e_i = \sum_{i,j} a_i a_j e_i \otimes e_j.
\]
Comparing coefficients yields $a_i^2 = a_i$ and $a_i a_j = 0$ for $i \ne j$. Thus, each vector $v_m$ is one of the basis vectors. The twelve words are partitioned into $d$ classes, and the differences between them within each class span the space of relations.

Let $m^{\rm op}$ be the word obtained by reversing each multiplication in $m$. The evaluation map for $\succ$ sends $v_m$ to $v_m \otimes v_{m^{\rm op}}$. Since $v_m \neq 0$, equal words must have equal opposites. Permuting the letters and taking the opposite word act transitively on the set of twelve words. Consequently, all classes have the same size. Comparing dimensions yields
\[
2d + 24 = \dim(P * P)(3) \leq \dim(P(3) \otimes P(3)) = d^2.
\]
Since $d$ must divide $12$, either $d = 12$ or $d = 6$. The former case corresponds to the magmatic operad.

Suppose $d = 6$, so that each class contains two words. Let us call the two letters multiplied first the \emph{inner pair}. Assume that a word and its partner share the same inner pair. By transitivity, this property would hold for all six classes, two classes for each of the three possible inner pairs. In this scenario, a ternary tensor word would have the same inner pair in both factors of the tensor product. Its image would then lie within the span of at most $3 \cdot 2^2 = 12$ basis tensors, whereas the free square has dimension $36$. Therefore, the partner of any given word must have a different inner pair.

Consider the partner of $(ab)c$. With the parentheses on the right, the only possibilities are $a(bc)$, $a(cb)$, $b(ac)$, or $b(ca)$. If $(ab)c = a(cb)$, then the opposite law implies $c(ba) = (bc)a$. By relabeling the letters, the right-hand side becomes $(ab)c$. This leads to $(ab)c = b(ac)$, which places three words into a single class. The same argument, applied in reverse, rules out $b(ac)$. The first and last options yield $\As$ and $\Sh$, respectively.

If the other word is left-bracketed, applying the corresponding permutation twice must return $(ab)c$. This permutation is a transposition, and it must alter the inner pair $\{a,b\}$. The two possibilities yield $(ab)c = (ac)b$ and $(ab)c = (cb)a$. In each case, the right-bracketed law is determined by passing to the opposite multiplication.

Conversely, in each of the four presentations, the partition into six pairs of words is preserved under passage to the opposite multiplication. Both $\prec$ and $\succ$ satisfy the relations of $P$. Each class of words contains representatives featuring two of the three possible inner pairs; consequently, any two classes have representatives with a common inner pair. Thus, all 36 basis tensors belong to $(P \circ P)(3)$. The mapping from $(P * P)(3)$ to $(P\circ P)(3)$ is an isomorphism, as its domain also has dimension 36. This proves the equality of the quadratic presentations. For $P = \Mag$, the first tree and the branching orders of the second tree reconstruct the word in $\prec$ and $\succ$ for any given arity.
\end{proof}

For example, in an operad defined by the relation $(ab)c = c(ab)$, two terms within each class share the same inner pair. All four tensors corresponding to a given inner pair appear, and the white square has a ternary dimension of $3 \times 4 = 12$. Bremner and Dotsenko~\cite{BD} classify single-relation operads under the assumption that $P(n)$ is a regular $S_n$-module for each $n$.

\begin{theorem}\label{mixedclass}
Let $P$ and $Q$ be binary quadratic operads with a single multiplication. Suppose $\prec$ and $\succ$ induce an isomorphism $P*Q \simeq P \circ_R Q$, with the first generator mapping to $\prec$. Then $P$ and $Q$ must have identical defining relations with respect to their respective multiplication operations. In particular, the five pairs $(P, P)$ identified in Theorem~\ref{classification} constitute all possible solutions.
\end{theorem}
\begin{proof}
Index the twelve ternary words by $i$. Let $i'$ denote the index of the word opposite to word $i$, and let $p_i$ and $q_i$ represent the corresponding classes of word $i$ within the two operads. Each $p_i$ appears as the first factor in a mixed word, while each $q_i$ appears as the second factor. Indeed, reversing the branches at a single vertex allows for the realization of any specified second word. Since the mixed ternary words are non-zero in $P*Q$, all $p_i$ and $q_i$ must be non-zero. The two copies of the factors within the free product provide the following embeddings:
\begin{equation}\label{eq:ternary-maps}
p_i\longmapsto p_i\otimes q_i,\qquad
q_i\longmapsto p_i\otimes q_{i'}.
\end{equation}
A dependence of the form $\sum_i c_i p_i = 0$ with minimal support is unique up to a scalar factor; otherwise, a linear combination of two such independent dependences on the same support would yield a dependence with smaller support. Applying a functional $h$ on $Q(3)$ to the first embedding results in the relation $\sum_i c_i h(q_i)p_i = 0$. Consequently, $h(q_i)$ is constant on the support for any $h$, and the corresponding $q_i$ are equal. In particular, if $p_i$ and $p_j$ are proportional, then $q_i = q_j$.

Choose a functional $f$ on $P(3)$ such that $f(p_i) \neq 0$ for each $i$. This is possible because the field $k$ is infinite. The contraction by $f$ maps the image of the second embedding onto $Q(3)$, as the vectors $f(p_i)q_{i'}$ span this space. By considering dimensions, it follows that this contraction is an isomorphism from that image onto $Q(3)$.

Let $\sum_i c_i q_i = 0$ be a minimal dependence (i.e., a dependence with minimal support). Applying the second embedding, followed by contraction with the functional $f$, yields a minimal dependence among the vectors $f(p_i)q_{i'}$. Contraction with any other functional $g$ results in a dependence among the same vectors, with coefficients $c_i g(p_i)/f(p_i)$. By uniqueness, the ratio $g(p_i)/f(p_i)$ must be constant over the support. Since this holds for any $g$, all corresponding vectors $p_i$ are proportional. The first embedding then implies that all $q_i$ within this support are equal to one another. Consequently, the distinct vectors among the $q_i$ are linearly independent.

If $q_i = q_j$, then the second mapping from~\eqref{eq:ternary-maps} implies $p_i \otimes q_{i'} = p_j \otimes q_{j'}$. Since the two non-zero factors $q_{i'}$ and $q_{j'}$ are proportional, and thus, by the linear independence of distinct $q$ vectors, equal, it follows that $p_i = p_j$. We have therefore proven that $p_i = p_j$ if and only if $q_i = q_j$. Furthermore, based on the argument involving a functional $h$, any minimal dependence among the $p_i$ can only occur among equal vectors. It follows that both spaces of ternary relations are spanned by the same differences of words. Since both operads are quadratic, their presentations coincide.
\end{proof}

The four nonmagmatic types of multiplication mentioned in Theorem~\ref{classification} can also be derived from a condition imposed on ideals. A variety is called a \emph{$2$-variety} if, for any two-sided ideal $I$, its square $I^2$ is also a two-sided ideal. Here, $I^2$ is defined as the linear span of all products of the form $uv$, where $u, v \in I$. Anderson and Kleinfeld~\cite{AK} examined this condition in the context of power-associative algebras.

\begin{proposition}\label{prop:ideals}
Let $P$ be a quadratic operad with a single multiplication operation, whose defining identities are expressed as equalities between monomials. Suppose that its variety is a $2$-variety and is closed under the opposite multiplication. Then $\dim P(3) \le 6$. Equality is attained precisely for $\As$, $\Sh$, $\Bi$, and $\Iv$.
\end{proposition}
\begin{proof}
Consider the ideal $I=(u,v)$ in the free algebra generated by the elements $u, v, x$. Since $uv \in I^2$ and $I^2$ is an ideal, the elements $(uv)x$ and $x(uv)$ also belong to $I^2$. In a multilinear product of two elements from $I$ composed of these three letters, one of the factors must contain $u$, and the other must contain $v$. Consequently, the inner pair of elements is either $\{u, x\}$ or $\{v, x\}$. Since the classes of monomials form a basis, for each of the elements $(uv)x$ and $x(uv)$, there exists a representative with a different inner pair. Relabeling the variables leads to an analogous conclusion for any ternary word. Thus, each class contains at least two words. In dimension six, each class contains exactly two words. Closure under the opposite multiplication yields precisely the four pairings that appear in the proof of Theorem~\ref{classification}. Conversely, let $u, v \in I$, and let $x$ be an arbitrary element of the algebra. In the table below, for each case, both factors of the outer product belong to the ideal $I$.
\[
\begin{array}{c|cc}
& (uv)x & x(uv)\\\hline
\As & u(vx)&(xu)v\\
\Sh & v(xu)&(vx)u\\
\Bi &(ux)v&u(xv)\\
\Iv &(xv)u&v(ux).
\end{array}
\]
\end{proof}

According to the weight criterion~\cite{KS}, each of these four operads satisfies the relation $\Nov \circ P = \Nov \otimes P$. This white product governs the operations $x\,d(y)$ and $d(x)y$ in a differential $P$-algebra~\cite{KSO}; in particular, when $P=\As$, one obtains noncommutative Novikov algebras~\cite{SK}. The condition imposed on ideals also ensures that the quadratic operad satisfies the Dong property~\cite{Dong,KS}.

\begin{proposition}\label{prop:duality}
The operads $\As, \Sh, \Bi$, and $\Iv$ are self-dual. Among them, only $\As$ is a Koszul operad.
\end{proposition}
\begin{proof}
Under the standard pairing associated with quadratic duality~\cite{GK}, ternary words are orthogonal, and the sign changes when the placement of parentheses is altered or two letters are swapped. Consequently, the two words in each defining relation have opposite signs. Since the six defining differences have disjoint supports, they span a six-dimensional isotropic subspace within the twelve-dimensional space of ternary words. Thus, in all four cases, $R=R^\perp$.

The operad $\As$ is a Koszul operad~\cite{LV}, whereas $\Bi$ and $\Sh$ are not~\cite{DIT,AKS}. For the operad $\Iv$, consider the series $f(t)=\sum_{n\ge1}\dim\Iv(n)t^n/n!$. Formula~\eqref{eq:invertive-dimension} yields
\[
-f(-f(t))=t-\frac{7}{12}t^7+O(t^8).
\]
Since a self-dual Koszul operad must satisfy the identity $-f(-f(t))=t$, it follows that $\Iv$ is not a Koszul operad.
\end{proof}

For the operads $\As$ and $\Sh$, the six classes of words and the six defining differences each form a free orbit of the group $S_3$ (with one relation for each ordering of the letters). Thus, both the ternary component and the space of relations are regular $S_3$-modules. For the operads $\Bi$ and $\Iv$, a transposition that leaves a class fixed swaps its two representatives. Each bracketing contributes $\operatorname{Ind}_{S_2}^{S_3}\mathbf1$ to the ternary component and $\operatorname{Ind}_{S_2}^{S_3}\operatorname{sgn}$ to the space of relations. Consequently, the operads $\As$ and $\Sh$ appear in Theorem 2 of~\cite{K}, while $\Bi$ and $\Iv$ appear in Theorem 1. The same quadratic duality pairing also ensures self-duality for the operad defined by the law $(ab)c=c(ab)$ discussed above. The quadratic dual of $\Mag$ has zero ternary component.

All four varieties are Lie-admissible. For the commutator $[a,b]=ab-ba$, the Jacobiator is the alternation of the expression $(ab)c-a(bc)$. In the varieties $\As$ and $\Sh$, the alternations of both terms coincide. In $\Bi$ and $\Iv$, each of the two bracketed monomials is invariant under a transposition of the variables, and its alternation is equal to zero.

\section{Classification up to an arbitrary isomorphism}\label{sec:abstract}

In this section we classify the pairs $(P,Q)$ satisfying~\eqref{eq:main} up to isomorphism and interchange of the factors. We do not prescribe the images of the binary generators.

For $s\in k^\times$, let $A_s,S_s$ be defined, respectively, by
\[
             (ab)c=s\,a(bc),\qquad (ab)c=s\,b(ca).
\]
Passing to the opposite multiplication replaces $s$ by $s^{-1}$ in both laws. In particular, $A_1=\As$, and $A_{-1}$ is the anti-associative operad~\cite{Remm}. We have
\begin{equation}\label{eq:parameters}
                 A_p\circ_R A_q \simeq A_{pq}*A_{p/q}.
\end{equation}
The operations $\prec,\succ$ satisfy the identities of $A_{pq},A_{p/q}$, respectively. Hence the free product on the right maps onto the quadratic product on the left. In each factor the six left-bracketed ternary monomials form a basis, and each basis line has representatives with two different inner pairs. Any two basis lines therefore have a common inner pair. All $36$ basis tensors occur in the white product, which is also the dimension of the free product in arity three. This proves the isomorphism.

Let $D$ have a commutative generator $c$ and an anti-commutative generator $b$, with defining relations
\begin{equation}\label{eq:polarized-D}
 c(c(x,y),z)=c(x,c(y,z)),\qquad
 b(b(x,y),z)=-b(x,b(y,z)).
\end{equation}
There are no mixed relations between $c$ and $b$. Equivalently, $D$ has one multiplication without symmetry, $c+b$, whose symmetric and skew parts are $c$ and $b$ (see~\cite{MR}). The operad generated by $b$ alone is the quadratic dual of the mock-Lie operad~\cite{Zus}.

\begin{theorem}\label{thm:abstract-closed}
Let $P,Q$ be reduced symmetric binary quadratic operads over an algebraically closed field of characteristic zero, with finite-dimensional spaces of generators. Apart from the pair of unit operads, the solutions of~\eqref{eq:main} consist of nine squares and two unordered pairs of nonisomorphic operads.

\noindent\textup{(i)} If each factor has one multiplication without symmetry, the squares are
\[
    \Mag,\quad D,\quad \As,\quad \Sh,\quad \Bi,\quad \Iv.
\]
The two pairs of nonisomorphic operads are $(A_p,A_{p^{-2}})$ and $(S_p,S_{p^{-2}})$, where $p$ is a primitive fifth root of unity.

\noindent\textup{(ii)} If each factor has two commutative multiplications $\mu,\nu$, the squares are the free operad on $\mu,\nu$, the operad $\mathrm{Com}*\mathrm{Com}$, and the operad defined by the identities
\begin{equation}\label{eq:mixed-commutative}
 \mu(\nu(x,y),z)=\mu(\nu(y,z),x),\qquad
 \nu(\mu(x,y),z)=\nu(\mu(y,z),x).
\end{equation}
\end{theorem}

Set $E=P(2)$ and $F=Q(2)$. In arity two,~\eqref{eq:main} gives $E\oplus F\simeq E\otimes F$ as $S_2$-modules. If either space is zero, both are zero, giving the pair of unit operads. Otherwise $(\dim E-1)(\dim F-1)=1$, so $\dim E=\dim F=2$. The traces $s,t$ of the transposition on $E,F$ satisfy $s,t\in\{-2,0,2\}$ and $s+t=st$. Thus $(s,t)=(0,0)$ or $(2,2)$, giving two regular modules or two two-dimensional trivial modules.

Number the pairs $\{1,2\},\{1,3\},\{2,3\}$ in this order. Let $U_i\subset P(3)$ and $V_i\subset Q(3)$ be spanned by the monomials in which pair $i$ is multiplied first. For example, $U_1$ is spanned by $u(v(x_1,x_2),x_3)$ with $u,v\in E$. Define $V_1$ in the same way using $F$. We put the inner product on the left and write its variables in increasing order. A change of binary generators preserves the inner pair.

\begin{lemma}\label{lem:abstract-dim}
If~\eqref{eq:main} holds and $\dim E=\dim F=2$, then $\dim U_i=\dim V_i=4$ for every $i$. For $i\ne j$ the dimensions of $U_i\cap U_j$ and $V_i\cap V_j$ agree, as do the dimensions of the two triple intersections. The possibilities are
\[
\begin{array}{c|c|c}
 \dim(U_1\cap U_2)&\dim(U_1\cap U_2\cap U_3)&\dim P(3)=\dim Q(3)\\ \hline
 0&0&12\\
 2&0&6\\
 2&2&8.
\end{array}
\]
\end{lemma}

\begin{proof}
An isomorphism of binary operads maps the subspace for a fixed inner pair onto the subspace for the same pair. In $P*Q$ this is the direct sum of $U_i$, $V_i$, and the two mixed spaces $E\otimes F$ and $F\otimes E$, the latter two being of dimension four. In $P\circ_R Q$ it is $U_i\otimes V_i$. Hence
\[
\dim U_i+\dim V_i+8=\dim U_i\cdot\dim V_i.
\]
Since $0\le\dim U_i,\dim V_i\le4$, we have $\dim U_i=\dim V_i=4$. Thus the maps $E\otimes E\to U_i$ and $F\otimes F\to V_i$ given by composition of the two operations at pair $i$ are isomorphisms.

Mixed monomials with different inner pairs are independent in $P*Q$. Thus the intersection for pairs $i,j$ is $(U_i\cap U_j)\oplus(V_i\cap V_j)$ in $P*Q$ and $(U_i\cap U_j)\otimes(V_i\cap V_j)$ in $P\circ_R Q$. The latter follows by choosing bases adapted to the two subspaces in each factor. The same formulas hold for triple intersections. The sum of the two dimensions equals their product, so both are zero or both are two. Permuting variables gives the same dimensions for every $i\ne j$.

The dimension of $(P*Q)(3)$ is $\dim P(3)+\dim Q(3)+24$. Suppose that the pairwise intersections are zero. The projection to $(P(3)/U_2)\otimes(Q(3)/V_3)$ is zero on $U_2\otimes V_2$ and $U_3\otimes V_3$ and is injective on $U_1\otimes V_1$. By relabelling the three pairs we see that the sum of the three tensor spaces is direct. Hence $\dim P(3)+\dim Q(3)+24=48$. Since both dimensions are at most twelve, both equal twelve.

Suppose the pairwise intersections have dimension two and the triple intersection is zero. Then $U_1=(U_1\cap U_2)\oplus(U_1\cap U_3)$, and similarly for $U_2,U_3$. The subspace $U_2\cap U_3$ intersects $U_1$ trivially. Hence the three pairwise intersections form a direct sum and span $P(3)$. It follows that $\dim P(3)=6$ and, by the same argument, $\dim Q(3)=6$.

In the last case all pairwise intersections in each factor are equal. Write $H=U_1\cap U_2\cap U_3$ and $K=V_1\cap V_2\cap V_3$. Choose complements to $H$ in $P(3)$ and to $K$ in $Q(3)$, and write $U_i=H\oplus U_i'$ and $V_i=K\oplus V_i'$ using these complements. The spaces $U_i'$ intersect pairwise in zero, and so do the $V_i'$. Since $(P\circ Q)(3)=\sum_i U_i\otimes V_i$, we have
\[
 (P\circ Q)(3)=(H\otimes K)\oplus\bigl(H\otimes\textstyle\sum_i V_i'\bigr)
 \oplus\bigl((\textstyle\sum_i U_i')\otimes K\bigr)
 \oplus\bigoplus_i(U_i'\otimes V_i').
\]
The last sum is direct by the projection argument used in the first case. Since $\sum_i U_i'$ and $\sum_i V_i'$ have dimensions $\dim P(3)-2$ and $\dim Q(3)-2$, respectively, comparison of dimensions gives
\[
4+2(\dim Q(3)-2)+2(\dim P(3)-2)+12
=\dim P(3)+\dim Q(3)+24.
\]
Thus $\dim P(3)+\dim Q(3)=16$. Both dimensions are at most $2+3\cdot2=8$, so both equal eight.
\end{proof}

In the last two cases of Lemma~\ref{lem:abstract-dim}, let $L\subset E\otimes E$ and $M\subset F\otimes F$ correspond to $U_1\cap U_2$ and $V_1\cap V_2$ in the vertex labels of pair 1. The isomorphism induces injective $S_2$-module maps $g:E\to E\otimes F$ and $h:F\to E\otimes F$ with $E\otimes F=g(E)\oplus h(F)$. Comparing the intersections for pairs $1,2$ gives
\begin{equation}\label{eq:abstract-planes}
             (g\otimes g)L\ \oplus\ (h\otimes h)M=L\otimes M .
\end{equation}
On the right we use the identification $(E\otimes E)\otimes(F\otimes F)\simeq(E\otimes F)\otimes(E\otimes F)$ given by interchanging the middle factors.

\begin{lemma}\label{lem:abstract-lines}
Over an algebraically closed field, each of $L$ and $M$ contains exactly two lines of rank-one tensors. Moreover, there are bases $e_1,e_2$ and $e'_1,e'_2$ of $E$, and bases $f_1,f_2$ and $f'_1,f'_2$ of $F$, such that
\[
 L=\langle e_1\otimes e'_1,e_2\otimes e'_2\rangle,\qquad
 M=\langle f_1\otimes f'_1,f_2\otimes f'_2\rangle.
\]
Arrange the four basis tensors of $E\otimes F$ in the array
\[
\begin{pmatrix}
 e_1\otimes f_1 & e_1\otimes f_2\\
 e_2\otimes f_1 & e_2\otimes f_2
\end{pmatrix}.
\]
Then $g(E)$ and $h(F)$ are spanned by the two rows, the two columns, or the two diagonals of this array, respectively, up to interchanging the two spaces. Moreover, for every $i,j$, the tensors $e_i\otimes f_j$ and $e'_i\otimes f'_j$ belong to the same subspace, either $g(E)$ or $h(F)$.
\end{lemma}
\begin{proof}
Let $r$ be the dimension of the span of $(1\otimes\ell)(v)$ for $v\in L$ and $\ell\in E^*$, and let $s$ be the corresponding dimension for $M$. Applying all linear functionals to the second factor of~\eqref{eq:abstract-planes}, we obtain a space of dimension $r+s$ on the left, since $g(E)$ and $h(F)$ are complementary. On the right we obtain the tensor product of the two spaces of dimensions $r$ and $s$, since the functionals of the form $\lambda\otimes\mu$ with $\lambda\in E^*$ and $\mu\in F^*$ span $(E\otimes F)^*$. Hence $r+s=rs$, so $r=s=2$. Applying functionals to the first factor gives the same conclusion for the second factors of $L$ and $M$. In particular, neither $L$ nor $M$ has a common first or second tensor factor.

View $L$ as a space of $2\times2$ matrices. If every nonzero matrix in $L$ has rank one, we may write
\[
 L=\langle u_1\otimes v_1,u_2\otimes v_2\rangle.
\]
By the preceding argument, both $u_1,u_2$ and $v_1,v_2$ are linearly independent. But then $u_1\otimes v_1+u_2\otimes v_2$ has rank two, a contradiction. Thus $L$ contains an invertible matrix. Write $L=\langle A,B\rangle$ with $A$ invertible. Every line of rank-one matrices in $L$ has a representative $tA+B$, since no nonzero multiple of $A$ has rank one. The quadratic polynomial $\det(tA+B)$ has either one or two distinct roots over $k$, and each root gives one such line. The same argument applies to $M$.

Let $a$ and $b$ be the numbers of rank-one lines in $L$ and $M$, respectively. Since $E\otimes F=g(E)\oplus h(F)$, the matrices on the left of~\eqref{eq:abstract-planes} are block diagonal. Their ranks add across the two blocks, so a rank-one matrix belongs entirely to one of them. The maps $g\otimes g$ and $h\otimes h$ preserve the ranks of tensors, since $g$ and $h$ are injective. Thus there are $a+b$ rank-one lines on the left.

We now count the rank-one lines on the right. Let $u\otimes v$ be a nonzero rank-one tensor in the right-hand side of~\eqref{eq:abstract-planes}, where $u,v\in E\otimes F$. Applying functionals $\lambda,\mu\in F^*$ to the two factors from $F$, we obtain
\[
 (1\otimes\lambda)(u)\otimes(1\otimes\mu)(v)\in L.
\]
If $u$ has rank two, then $(1\otimes\lambda)(u)$ runs through all of $E$. Choose $\mu$ such that $w=(1\otimes\mu)(v)\ne0$. It follows that $E\otimes kw\subseteq L$. Since $\dim L=2$, we have $L=E\otimes kw$, contrary to the first paragraph. Similarly, if $v$ has rank two, we obtain $L=kw\otimes E$ for some nonzero $w\in E$, again a contradiction. Hence $u=e\otimes f$ and $v=e'\otimes f'$. Interchanging the middle factors, we obtain
\[
 (e\otimes e')\otimes(f\otimes f')\in L\otimes M,
\]
so $e\otimes e'\in L$ and $f\otimes f'\in M$. Conversely, each pair of rank-one lines in $L$ and $M$ gives a rank-one line on the right of~\eqref{eq:abstract-planes}, and distinct pairs give distinct lines. Hence there are exactly $ab$ such lines.

Comparing the two sides gives $a+b=ab$, whence $a=b=2$. We may therefore write
\[
 L=\langle e_1\otimes e'_1,e_2\otimes e'_2\rangle,\qquad
 M=\langle f_1\otimes f'_1,f_2\otimes f'_2\rangle.
\]
By the first paragraph, each of the four indicated pairs of vectors is a basis of the corresponding space.

The four rank-one lines on the right of~\eqref{eq:abstract-planes} are generated by
\[
 (e_i\otimes f_j)\otimes(e'_i\otimes f'_j),\qquad i,j=1,2.
\]
Each of these tensors belongs entirely to one of the two blocks on the left. Thus $e_i\otimes f_j$ and $e'_i\otimes f'_j$ belong either both to $g(E)$ or both to $h(F)$. Since the four tensors $e_i\otimes f_j$ form a basis of $E\otimes F$ and both subspaces have dimension two, each contains exactly two of them. The only possible partitions are by rows, by columns, or by diagonals.
\end{proof}

\begin{proof}[Proof of Theorem~\ref{thm:abstract-closed}]
If $\dim P(3)=12$, both factors have no relations. For regular generators this gives the magmatic square of Theorem~\ref{classification}. For two commutative generators in each factor, the free product is free on four commutative generators. Their tensor operations give sixteen independent tensors for each of the three inner pairs, with no relations between different pairs. Thus the quadratic white product is also free on four commutative generators.

Let $\dim P(3)$ be six or eight. By Lemma~\ref{lem:abstract-lines}, the partition is by rows, columns, or diagonals.

For rows, $e'_i\otimes f'_j\in e_i\otimes F$ gives $ke'_i=ke_i$. Both rank-one tensors spanning $L$ therefore have proportional first and second factors. The same holds for their images under $g\otimes g$, giving $kf'_j=kf_j$ for both $j$. Since each row $e_i\otimes F$ is invariant under reversal of arguments, each $ke_i$ is an eigenline. The column case is analogous with $E,F$ interchanged.

In the diagonal case, each of $g(E),h(F)$ contains only two lines of decomposable tensors in $E\otimes F$. By the lemma, the two lines of the corresponding inner tensors must be the same two lines, possibly interchanged. Hence $\{ke'_1,ke'_2\}=\{ke_1,ke_2\}$, and similarly in $F$.

\smallskip
\noindent\emph{Two commutative multiplications.}
Suppose both generators are commutative. The transposition $(12)$ fixes $U_1$ pointwise and interchanges $U_2$ with $U_3$, so $U_1\cap U_2=U_1\cap U_3$. Thus the case $\dim P(3)=6$ is impossible by Lemma~\ref{lem:abstract-dim}. If $\dim P(3)=8$, each transposition acts trivially on $H=U_1\cap U_2\cap U_3$, since it acts trivially on the space for the pair of variables it interchanges. Thus all operations in $H$ are symmetric in the three variables. The same holds for $K$ in $Q(3)$.

For rows or columns the outer and inner lines coincide in each factor. In the diagonal case the lines may also be interchanged, but interchanging them in just one factor exchanges the two diagonals. Hence, in suitable bases $\mu,\nu$ of each factor, $L,M$ have the same form, either
\[
 \langle\mu\otimes\mu,\nu\otimes\nu\rangle
 \qquad\text{or}\qquad
 \langle\mu\otimes\nu,\nu\otimes\mu\rangle .
\]
In the first case symmetry in the three variables is equivalent to associativity of $\mu$ and $\nu$. In the second case it is equivalent to~\eqref{eq:mixed-commutative}. For each of the two ternary monomials in the common intersection, the three inner pairs give two independent relations. These are all the relations, since $12-8=4$. The two operads are not isomorphic: in the first there are nonzero associative multiplications, whereas in the second an associative multiplication $u=a\mu+b\nu$ would satisfy $u\otimes u\in L$, so $a^2=b^2=0$.

Conversely, for either of these two operads define a map on the generators of its free square as follows:
\[
\begin{array}{c|cc}
 &\mu&\nu\\ \hline
 \text{first copy}&\mu\otimes\mu&\nu\otimes\nu\\
 \text{second copy}&\mu\otimes\nu&\nu\otimes\mu .
\end{array}
\]
In the first case all four images are associative. In the second case a composition of distinct operations within either row is symmetric in three variables in both factors. Thus the map gives a surjection onto the quadratic white square. Of the sixteen choices of outer and inner tensor operations, four give one tensor for all three inner pairs, and each of the other twelve gives three independent tensors, since the inner pairs are independent in at least one factor. Relations preserve the vertex labels, so the dimensions add to $4+12\cdot3=40$, the dimension of the free square in arity three. This proves the isomorphism.

\smallskip
\noindent\emph{One multiplication without symmetry.}
Let $\dim P(3)=8$. The transposition $(12)$ acts on the second factor of $U_1\simeq E\otimes E$ and preserves $L$. Since the two rank-one lines of $L$ have independent first factors, each second factor is an eigenvector of $(12)$. The same holds for $M$. In a diagonal partition the outer lines would then also be the symmetric and skew eigenlines. One diagonal would consist of symmetric operations and the other of skew-symmetric ones, whereas $g(E),h(F)$ are regular modules. Hence the partition is by rows or columns, and the outer and inner lines coincide. In symmetric and skew-symmetric generators $c,b$, both $L,M$ are spanned by $c\otimes c$ and $b\otimes b$.

The common intersections $H,K$ are $S_3$-modules of dimension two, and the isomorphism~\eqref{eq:main} induces $H\oplus K\simeq H\otimes K$ as $S_3$-modules. The trace of a three-cycle on either space is $2$ or $-1$. Since the sum of the two traces equals their product, both traces must equal $2$. Thus the three-cycle acts trivially on $H,K$. Together with the action of $(12)$, this implies that $c(c(x,y),z)$ is symmetric and $b(b(x,y),z)$ is alternating in the three variables. We obtain precisely the two identities~\eqref{eq:polarized-D}, whose $S_3$-translates give four independent relations. Since $\dim P(3)=\dim Q(3)=8$, both operads are $D$.

Conversely, define a map on the generators of $D*D$ by
\[
\begin{array}{c|cc}
 &c&b\\ \hline
 \text{first copy}&c\otimes c&c\otimes b\\
 \text{second copy}&b\otimes b&b\otimes c .
\end{array}
\]
The symmetric images are associative and the skew-symmetric images anti-associative. Equal outer and inner tensor operations give four ternary lines. For each of the twelve unequal choices the three inner pairs give independent tensors in at least one factor. Since relations preserve the vertex labels, the white product has dimension $4+12\cdot3=40=\dim(D*D)(3)$. The four images form a basis in arity two, proving the quadratic isomorphism.

Let $\dim P(3)=6$. The transposition $(12)$ interchanges $U_1\cap U_2$ and $U_1\cap U_3$, which are complementary in $U_1$. A partition by rows is impossible: the second factors of the rank-one tensors spanning $L$ would then be eigenvectors of $(12)$, so $L$ would be invariant. The case of columns is excluded by the same argument for $M$. Thus the array is divided into diagonals. Since both diagonals are invariant under reversal of arguments, reversal permutes the two outer lines in each factor. It cannot fix both lines in either factor: the inner lines form the same set, and fixing them would preserve the corresponding intersection. Hence reversal interchanges the two lines in each factor.

Choose $x\in E$ and $y\in F$ on these lines, so that the other lines are $kx^{\rm op}$ and $ky^{\rm op}$. Replacing $y$ by its opposite if necessary, we may assume $g(E)=\langle x\otimes y,x^{\rm op}\otimes y^{\rm op}\rangle$. Apply $g\otimes g$ to the rank-one tensor in $L$ with first factor $x$. By~\eqref{eq:abstract-planes}, its first factor $g(x)$ is proportional to $x\otimes y$ or $x^{\rm op}\otimes y^{\rm op}$. In the same way $h(y)$ is proportional to $x\otimes y^{\rm op}$ or $x^{\rm op}\otimes y$.

For a ternary monomial $m$, let $p_m,q_m$ be its classes in the generators $x,y$. None is zero. The tensors $p_m\otimes q_m$ span the six-dimensional ternary part of the image of $P$, generated by $x\otimes y$ or its opposite. Choose six monomials whose $p_m$ form a basis of $P(3)$. Their tensors are independent and hence span this space. The corresponding $q_m$ form a basis of $Q(3)$: expand any $p_w\otimes q_w$ in these six tensors and apply a functional on $P(3)$ taking value one on $p_w$. In these bases every $p_w\otimes q_w$ is a diagonal matrix of rank one, so $p_w,q_w$ lie on basis lines with the same index. This gives a common partition of the twelve monomials into six classes of proportional elements. Repeating the argument for $x\otimes y^{\rm op}$ shows that passage to the opposite multiplication preserves the partition.

Permutations of the variables and passage to the opposite multiplication act transitively on the twelve monomials. Hence each class contains two monomials. They have different inner pairs since the four monomials with a fixed pair are independent. As in the proof of Theorem~\ref{classification}, there are only four possible pairings, corresponding to $\As,\Sh,\Bi,\Iv$. Here the two monomials in a class can differ by a nonzero scalar.

For the pairings corresponding to $\Bi,\Iv$, the defining relations preserve the bracketing and interchange two variables. Thus their coefficients are $\pm1$. Let $(a,b)$ and $(c,d)$ be the coefficients of the left- and right-bracketed identities in the two factors. For $\prec,\succ$ these pairs become $(ac,bd)$ and $(ad,bc)$, respectively. Passing to an opposite multiplication interchanges the entries. Since the products of the two signs in the original and corresponding tensor operations must be equal, we have $ab=cd=abcd$. Hence $a=b$ and $c=d$. The two pairs for the tensor operations are now both $(ac,ac)$, so $a=c=ac=1$. We obtain only the squares of $\Bi$ and $\Iv$.

For the pairings corresponding to $\As,\Sh$, the relations change the bracketing. Let $p,q$ be their coefficients in $P,Q$. The coefficients of $\prec,\succ$ are $pq,p/q$, respectively, by the same computation as in~\eqref{eq:parameters}. Since the isomorphism can take either generator to the opposite tensor operation, we must have
\[
                  pq\in\{p,p^{-1}\},\qquad p/q\in\{q,q^{-1}\}.
\]
If either parameter is one, both are one. Otherwise the first condition gives $q=p^{-2}$ and the second gives $p=q^2$. Hence $p^5=1$. Conversely, if $p$ is a primitive fifth root and $q=p^{-2}$, the operations $(x\otimes y)^{\rm op}$ and $x\otimes y^{\rm op}$ have coefficients $p,q$, respectively. Each of the six ternary basis lines in either factor has representatives with two inner pairs. Thus all $36$ basis tensors occur in the white product, and the quadratic presentations agree by dimension. For $p=q=1$, Theorem~\ref{classification} gives the required isomorphism.

The two outer lines in each factor are intrinsic: for a fixed inner pair, interchanging its variables takes one pairwise intersection to the other and acts only on the second tensor factor. An isomorphism must therefore take a generator on one of these lines to a scalar multiple of a corresponding generator or its opposite. The four pairings are distinct and invariant under reversal. In either family $A_s,S_s$ the only possible parameter change is $s\mapsto s^{-1}$. The four primitive fifth roots form two inversion classes, represented by $p,p^{-2}$. This gives one unordered pair in each family.
\end{proof}

\smallskip
\noindent\emph{Forms of the operads with one multiplication.}
Let $k$ be an arbitrary field of characteristic zero, and suppose that $P(2),Q(2)$ are regular $S_2$-modules. Let $c,b$ be symmetric and skew-symmetric generators. For $T\in\{\As,\Sh,\Bi,\Iv\}$ and $\delta\in k^\times$, denote by $T^{(\delta)}$ the operad over $k$ whose defining relations are the identities of $T$ in the following multiplication over $k(\sqrt\delta)$:
\begin{equation}\label{eq:abstract-form}
x=c+\sqrt\delta\,b
\end{equation}
Replacing $\sqrt\delta$ by $-\sqrt\delta$ gives the opposite multiplication. The defining relations are invariant under this change, so they define a relation space over $k$. For example, the associative identity gives the following two relations by separating the even and odd powers of $\sqrt\delta$:
\begin{align*}
 c(c(u,v),w)-c(u,c(v,w))
   &=-\delta\bigl(b(b(u,v),w)-b(u,b(v,w))\bigr),\\
 c(b(u,v),w)+b(c(u,v),w)
   &=c(u,b(v,w))+b(u,c(v,w)).
\end{align*}

\begin{theorem}\label{thm:abstract-forms}
Suppose the spaces of binary generators of $P,Q$ are regular $S_2$-modules. Over a field $k$ of characteristic zero the squares satisfying~\eqref{eq:main} are $\Mag$, $D$ and
\[
  T^{(\delta)},\qquad
  T\in\{\As,\Sh,\Bi,\Iv\},\qquad
  [\delta]\in k^\times/(k^\times)^2 .
\]
For fixed $T$, two parameters give isomorphic operads exactly when $\delta/\delta'$ is a square in $k$. Entries with different types are pairwise nonisomorphic.

There are two unordered pairs with nonisomorphic factors if $\sqrt5\in k$, and none otherwise. To obtain them, let $p$ be a primitive fifth root of unity and take $\delta=1$ for $p\in k$; otherwise choose $\delta$ with $k(\sqrt\delta)=k(p)$. Impose the laws of $(A_p,A_{p^{-2}})$ or $(S_p,S_{p^{-2}})$ in the operations~\eqref{eq:abstract-form}.
\end{theorem}
\begin{proof}
Extend the scalars to an algebraic closure $\bar k$ of $k$. If $\dim P(3)=12$, there are no relations, so both factors are $\Mag$ over $k$ as well. If $\dim P(3)=8$, the symmetric and skew-symmetric lines of generators are already defined over $k$. Their generators satisfy~\eqref{eq:polarized-D}, so both factors are $D$.

If $\dim P(3)=6$, the unordered pair of outer lines is invariant under $\operatorname{Gal}(\bar k/k)$. Let $c,b$ be nonzero symmetric and skew-symmetric generators over $k$. The two lines, which reversal interchanges, can be written as $\bar k(c+u b)$ and $\bar k(c-u b)$ with $u\ne0$. Since the pair is Galois invariant, $u^2=\delta\in k^\times$. Rescaling $c,b$ over $k$ changes $\delta$ by a square, and if $\delta/\delta'$ is a square, a rescaling identifies the two pairs of lines. In each of the four square cases the relations are then the same in these generators. Passing to the opposite multiplication corresponds to $b\mapsto-b$. The four types remain distinct after scalar extension.

The square classes in the two factors must agree. Indeed, both $g(E)$ and $h(F)$ are defined over $k$. Over $\bar k$ they are the two diagonals of the array of outer lines. A Galois automorphism that interchanges the lines in just one factor would interchange the two diagonals. Hence the square roots in the two factors transform by the same sign, and their ratio belongs to $k^\times$.

Put $K=k(\sqrt\delta)$, where $[\delta]$ is the common square class. For either exceptional pair the coefficient $p$ belongs to $K$, since the two nonzero proportional monomials in its defining identity are defined over $K$. If $K\ne k$, the nontrivial automorphism of $K/k$ reverses the multiplication and sends $p$ to $p^{-1}$. Thus $p+p^{-1}\in k$ in either case. Since this element satisfies $t^2+t-1=0$, we have $\sqrt5\in k$. Conversely, if $\sqrt5\in k$, the equation $X^2-(p+p^{-1})X+1=0$ shows that $[k(p):k]\le2$. If $p\notin k$, then $K=k(p)$, and conjugation preserves the relations by reversing the multiplication and inverting the coefficient. If $p\in k$, the two lines must be defined over $k$, since otherwise conjugation would change $p$ to $p^{-1}\ne p$.

Finally, choose the same square root in the generators $x,y$ of the two factors. Over $K$ the assignments $x\mapsto x\otimes y$ and $y\mapsto x\otimes y^{\rm op}$ give the desired isomorphisms for the four squares. In either exceptional case take the opposite of the first tensor operation. Extend the maps to the opposite generators by reversal. If $K\ne k$, conjugation reverses both generators and commutes with these assignments. The maps are therefore defined over $k$, and they are isomorphisms since they become isomorphisms after scalar extension.
\end{proof}

In particular, for regular $S_2$-modules of generators the number of squares is $2+4\bigl|k^\times/(k^\times)^2\bigr|$. For $k=\mathbb C,\mathbb R,\mathbb Q$ we obtain
\[
\begin{array}{l|ccc}
 k & \mathbb C & \mathbb R & \mathbb Q\\ \hline
 \text{squares} & 6 &10 & \aleph_0\\
 \text{unordered pairs with }P\not\simeq Q & 2 &2 &0 .
\end{array}
\]

\section{Finite presentations of white squares}\label{sec:finite}

\begin{theorem}\label{thm:as}

The white square of $\As$ is isomorphic to $\As*\As$.
\end{theorem}
\begin{proof}
Contract the edges joining vertices with the same operation in a monomial tree, retaining the order of inputs. Associativity of either operation leaves the resulting tree unchanged. Conversely, its binary expansions differ only by associativity at its vertices. Thus a basis of $\As*\As$ consists of plane trees with labelled leaves and different operations at adjacent internal vertices.

Number the variables $1,\ldots,n$ in the first associative factor. The subtrees at the root occupy consecutive intervals, which occur in the same order in the second factor for $\prec$ and in reverse order for $\succ$. In the former case cut the second word after each proper prefix whose letters are $\{1,\ldots,j\}$; in the latter case use the prefixes of the largest $j$ letters. The two kinds of proper prefix cannot occur together, since prefixes are nested. These cuts correspond precisely to the boundaries between the subtrees at the root. An additional cut within a subtree would introduce a cut of the same type within that subtree, whereas its root is labeled by the opposite operation. Thus, the two orderings uniquely determine the root and its subtrees, and by induction, the entire tree. Consequently, distinct basis monomials in the operad $\As*\As$ correspond to distinct basis tensors.
\end{proof}

This description corresponds to the decomposition of separable permutations into blocks~\cite{AA,Bassino}. If the ordering in the first factor is fixed as $1234$, then the only orderings absent from the second factor are $2413$ and $3142$. It follows that $\dim(\As\circ\As)(4) = 24 \cdot 22 = 528$, whereas $\dim(\As\otimes\As)(4) = 24^2 = 576$.

In a free bicommutative algebra, a multilinear basis monomial of degree $n \ge 2$ is determined by a partition into nonempty left and right sets~\cite{DIT}. For a product $ab$, these sets are $\{a\}$ and $\{b\}$. Multiplying by a variable adds that variable to the corresponding set. When two monomials of degree at least two are multiplied, the sets on each side are combined by taking their unions. Thus, $\dim\Bi(n) = 2^n - 2$. Issues concerning codimensions and the Specht problem are addressed in~\cite{Dr,DZ}.

In a basis tensor from $\Bi(n)\otimes\Bi(n)$, each variable is associated with one of four pairs of sides from the set $\{L,R\}^2$. There must exist two variables on opposite sides in both factors; otherwise, all variables would lie in the same row or the same column of the table $\{L,R\}^2$, which contradicts the condition that both sides must be represented in each factor. First, these two variables are multiplied: their relative order is determined by the first factor, while the choice of the operation $\prec$ or $\succ$ is determined by the second. Then, the remaining variables are adjoined one by one, following the same principle. In this way, every basis tensor is obtained, and, consequently,
\begin{equation}\label{eq:bicom-square}
 \Bi\circ \Bi=\Bi\otimes\Bi,\qquad \dim (\Bi\circ \Bi)(n)=(2^n-2)^2\quad(n\ge2).
\end{equation}

\begin{theorem}\label{thm:bicom}
A defining system of identities of $\Bi\circ\Bi$ consists of the two bicommutative identities for each of $\prec,\succ$ and the following thirteen identities of degree four. In each of the first two lines, $\diamond$ stands for both $\prec$ and $\succ$.
$$a\succ(b\prec(c\diamond d)) = b\prec(a\succ(c\diamond d)),\;\;\;a\succ((b\diamond c)\prec d) = (a\succ(b\diamond c))\prec d,$$
$$a\prec((b\diamond c)\succ d) = (a\prec(b\diamond c))\succ d,\;\;\;((a\diamond b)\prec c)\succ d = ((a\diamond b)\succ d)\prec c,$$
$$a\prec((b\prec c)\prec d) = (a\prec c)\succ(b\prec d),\;\;\;a\succ((b\succ c)\succ d) = (a\succ c)\prec(b\succ d),$$
$$a\succ((b\prec c)\succ d) = (a\succ(b\prec c))\succ d,\;\;\;a\succ((b\prec c)\succ d) = (a\succ d)\prec(b\prec c),$$
$$a\succ((b\prec c)\succ d) = (b\prec(a\succ d))\prec c.$$
This system is irredundant. The space of relations of degree four modulo the consequences of the cubic identities requires thirteen $S_4$-generators.
\end{theorem}
\begin{proof}
The stated identities hold because the left and right sets in both factors coincide for the two sides of each identity. There are $5 \cdot 24 \cdot 2^3 = 960$ multilinear monomials of degree four, constructed using two operations without symmetry.

Let us connect two monomials with an edge if one can be obtained from the other by a single application of an identity. The quotient space possesses a basis whose elements are indexed by connected components. The cubic identities give $508$ such components; the addition of thirteen identities of degree four reduces this number to $196$. Since $\dim(\Bi\circ\Bi)(4) = 14^2 = 196$ by~\eqref{eq:bicom-square}, all identities of degree four follow from the proposed system. The dimension of the space of new relations of degree four is $508 - 196 = 312 = 13 \cdot 24$; consequently, the $S_4$-translates of these thirteen identities form a basis. In particular, thirteen generators are necessary.

Fix a subword consisting of two letters and trace the path from it to the root. If a product $U$ lying on this path is multiplied by another product $V$, we treat the two factors within $U$ and the two factors within $V$ as four distinct variables. Keeping their product $U$ intact, we adjoin the two factors of $V$ individually, while respecting the required sides in both tensor coordinates. The resulting equality constitutes a valid identity of degree four in four variables; therefore, it is derivable from the proposed system and remains true under substitution. Repeating this step allows one to reduce every subtree attached to the path to individual variables. Two consecutive variables can be adjoined in either order: together with the two factors of the preceding product, they give a quartic identity that preserves both partitions. Let us choose a fixed initial pair of variables on opposite sides in both factors. If the chosen variables are not already part of the original initial pair, we move them to the beginning of the list of variables to be adjoined. An identity involving at most four variables allows us to replace the original pair with the chosen one. Thus, any monomial with given partitions reduces to the same initial product, followed by the remaining variables in a fixed order. Their sides in both factors determine the operations to be used. This proves the completeness of the system. The four cubic identities are independent, as they involve different operations or different bracketings.
\end{proof}

In a shift associative algebra, all monomials involving the same set of $n \ge 5$ distinct variables coincide~\cite{HJM}. Cases of lower degrees were examined in~\cite{PV}, and a basis for the free shift associative algebra was obtained in~\cite{AKS}.

\begin{theorem}\label{thm:shift}
The white square of the operad $\Sh$ coincides with its Hadamard square: $\Sh\circ\Sh=\Sh\otimes\Sh$. A minimal defining system consists of the shift associative identity for each of the operations $\prec$ and $\succ$ and sixteen identities of degree four.
\end{theorem}
In the first six equations, we also include the identities obtained by interchanging the operations $\prec$ and $\succ$.
$$(a\prec b)\prec (c\prec d) = (a\succ b)\prec (c\succ d),\;\;\;(a\prec b)\prec (c\succ d) = (a\succ b)\prec (c\prec d),$$
$$a\prec (b\succ (c\prec d)) = ((a\prec b)\succ c)\prec d,\;\;\;a\prec (b\succ (c\succ d)) = ((a\succ b)\succ c)\prec d,$$
$$(a\prec (b\succ c))\succ d = b\succ ((a\succ d)\prec c),\;\;\;(a\prec b)\prec (c\succ d) = (b\prec a)\prec (d\succ c).$$
The remaining four are
$$a\prec (b\prec (c\succ d)) = ((a\prec b)\succ c)\succ d,\;\;\;a\prec (b\succ (c\prec d)) = c\succ (d\prec (a\succ b)),$$
$$a\prec (b\succ (c\succ d)) = c\succ (d\prec (a\prec b)),\;\;\;(a\prec (b\succ c))\succ d = c\prec ((d\prec a)\succ b).$$
\begin{proof}
Both sides of every listed identity have the same image in $\Sh(4)\otimes\Sh(4)$. As above, count connected components of the graph of monomials. The last three columns give the dimensions after imposing the cubic identities, after imposing the whole system, and the dimension of the image in the Hadamard product.
\[
\begin{array}{c|rrrrr}
 n&\text{words}&\dim\Sh(n)&\text{cubic laws}&\text{all listed laws}&
 \text{image}\\\hline
 3&48&6&36&36&36\\
 4&960&12&504&144&144\\
 5&26880&1&9842&1&1
\end{array}
\]
Impose the first six identities, each followed by its interchange, then the last four. The first ten decrease the dimension by $24$ each, the next two by $12$ each, and the last four by $24$ each. The quartic kernel has dimension $504-144=360=15\cdot24$. If fifteen identities generated it, it would be a quotient of fifteen regular $S_4$-modules, hence isomorphic to their direct sum. But $(ab)(cd)$ fixes eight of the $504$ cubic classes and sixteen of the $144$ image classes, so its trace on the kernel is $8-16=-8$. Its trace on a regular module is zero. Thus at least sixteen identities are needed.

By the table, all monomials in five variables are equal modulo the listed identities. Suppose all monomials of degree $r\ge5$ are equal. Two monomials of degree $r+1$ containing the same two-letter subword are equal, by contracting it and using induction. Subwords on disjoint pairs occur together in some monomial. For intersecting pairs choose a third pair disjoint from their union. Since every monomial contains a two-letter subword, all monomials of degree $r+1$ are equal. Their common class is nonzero by evaluation of both operations as ordinary commutative associative multiplication. The table and $\dim\Sh(n)=1$ for $n\ge5$ prove the assertion in all arities.
\end{proof}

\begin{proposition}
In every arity, $\As\circ\Bi=\As\otimes\Bi$. In particular, $\dim(\As\circ\Bi)(n)=n!(2^n-2)$ for $n\ge2$.
\end{proposition}
\begin{proof}
Prescribe the order of variables in $\As$ and their left and right sets in $\Bi$. The order contains two consecutive variables from different sets. Multiply them first, choosing $\prec$ or $\succ$ to give their sides in the second factor. Enlarge the interval one neighbouring variable at a time. Its position determines the side in the first factor, and the choice of operation gives its prescribed side in the second. This realizes the required tensor.
\end{proof}

\section{The two invertive laws}\label{sec:invertive}

Kazim and Naseeruddin~\cite{Kazim} considered groupoids with the identities $(ab)c=(cb)a$ and $a(bc)=c(ba)$ under the name of almost semigroups. The first of these identities alone implies $(ab)(cd)=(ac)(bd)$~\cite{PS}. We will describe the multilinear monomials in the free algebra satisfying both invertive identities. For this purpose consider the following operation on the field $\mathbb F_4$:
\[
                         u*v=\omega u+\omega^2v
\]
where $\omega^2+\omega+1=0$. In a multilinear monomial for this operation, the coefficient of a variable is $\omega^{l+2r}$ if its path from the root contains $l$ left branches and $r$ right branches (see also~\cite{LW}). We call this coefficient the colour of the variable. The field $\mathbb F_4$ is used only to describe monomials; the ground field of the operad is still $k$.

Put colour $1$ on the output edge. At a vertex with an output color $t$, the left and right input edges have colors $\omega t$ and $\omega^2t$, respectively. The sum of these three colors is zero. The coefficients of $a, b, c$ in the expression $(ab)c$ are $(\omega^2, 1, \omega^2)$, while in the expression $a(bc)$ they are $(\omega, 1, \omega)$. Both triples of coefficients remain invariant under the permutation of $a$ and $c$. During substitution, all colors within the substituted tree are multiplied by the color of the edge at which the substitution is performed. Thus, the two invertive identities preserve the colors of all variables.

For a monomial composed of two operations, $\prec$ and $\succ$, we color the same tree twice, with the order of the input edges at each vertex labeled by $\succ$ reversed for the second coloring. As a result, each edge is assigned a pair of colors. The assignment of pairs to the labeled external edges (including the output edge) constitutes the \emph{profile} of the monomial. The three-color rule at a vertex is also mentioned in~\cite{CRZ}.

If the output edge is not fixed, the tree can be viewed as trivalent, with the variables and the output corresponding to the external edges. Summing the equations for the vertices on one side of an internal edge reveals that the color of that edge is equal to the sum of the colors of the external edges located on the same side. Conversely, suppose a tree is colored using two coordinates such that, in each coordinate, the three colors at any given vertex are distinct and nonzero. If we designate one of the external edges as the output edge, we can scale both coordinates such that this edge is assigned the color pair $(1, 1)$. If the output edge of a vertex corresponds to a pair $(t, u)$, then the left input edge will have first color $\omega t$ and second color $\omega u$ (for the operation $\prec$) or $\omega^2 u$ (for the operation $\succ$). Thus, a colored tree with a chosen output edge uniquely determines the corresponding monomial.

\begin{lemma}\label{real}
Let $N \ge 3$. A list of $N$ pairs of nonzero elements from the field $\mathbb{F}_4$ can be realized on the external edges of a trivalent tree if and only if the sum of the elements in each coordinate is zero and neither coordinate is constant. Any external edge may be chosen as the output edge, after which the colors can be scaled such that this edge corresponds to the pair $(1, 1)$.
\end{lemma}
\begin{proof}
The sums of all elements in both coordinates are equal to zero by virtue of the equations at the vertices. Two external edges meeting at a single vertex differ in both colors; therefore, neither coordinate is constant. Conversely, we replace two elements that differ in both coordinates with their sum, choosing them such that neither of the resulting coordinates becomes constant. In a list with zero sum, all three color multiplicities have the same parity. For $N=3$, each coordinate contains all three colors, which corresponds to a single vertex. If $N \ge 4$ is even, we choose two elements that differ in the first coordinate. If their second colors coincide, there exists an element with a different second color that differs from at least one of the chosen elements in both coordinates. After such a contraction, the length of the list becomes odd, while the sums of the elements remain zero. Consequently, all three multiplicities in each coordinate are odd.

For odd $N\ge5$, all three colors are present in each coordinate. Contraction leads to a constant coordinate only if the multiplicities of colors are equal to $(N-2, 1, 1)$ and the two colors that occur once are contracted. Thus, no more than two pairs of positions are prohibited. There are at least three pairs that differ in both coordinates: take three elements that have different colors in the first coordinate. If their colors in the second coordinate are also different, then all three pairs satisfy the condition. If they take only two values, then two pairs are suitable, and an element containing the missing color in the second coordinate produces a third pair. If the colors in the second coordinate coincide, we take one element for each of the missing colors; each of them differs in both coordinates from at least two original elements. Therefore, a contraction is possible in which both coordinates remain nonconstant. Using induction and reversing the contraction, we obtain the desired tree. Taking the two coordinates to coincide proves the corresponding statement for a single coloring.
\end{proof}

We call a list that satisfies the conditions of Lemma~\ref{real} \emph{admissible}. Let us fix such a list for $N=n+1\ge5$ labeled external edges, including the output edge. A \emph{cherry} is a pair of external edges emerging from the same vertex. According to Lemma~\ref{real}, a pair of positions forms a possible cherry if and only if their corresponding elements differ in both coordinates and their contraction results in an admissible list. We construct a graph whose vertices are such pairs. We connect two disjoint pairs with an edge if their simultaneous contraction also produces an admissible list. This means that both cherries can be present in a tree at the same time. All the cherries of one tree form a connected subset of this graph.

\begin{lemma}\label{graph}
Two monomials with a fixed profile are equal modulo the profile-preserving identities of lower degree if and only if the cherries of their corresponding trees belong to the same connected component of the constructed graph.
\end{lemma}
\begin{proof}
If two trees have a common input cherry, contract it in both trees. The resulting monomials have the same profile and lower degree. Substituting the original product of two variables into the identity for these monomials proves the equality of the original expressions. If the cherry includes the output edge, then the monomials have the same outer operation, as well as the same variable in the same position. The remaining subtrees after scaling have the same profiles, so their equality follows from the identities of lower degree. Adjacent cherries can be realized in the same tree. Thus, walking along a path in the graph leads to equivalent monomials.

Conversely, applying an identity of lower degree preserves at least one cherry. If a variable is replaced by a monomial in at least two variables, we can choose a cherry within that monomial. Otherwise, the identity is applied to a proper subword. Consider the output edge of this subword as an external edge of the remaining tree. If there is only one internal vertex in this part of the tree, then its other two edges form a cherry. Otherwise, the tree of internal vertices has at least two leaves, resulting in two disjoint cherries. At least one of them does not contain the output edge of the subword. Consequently, each application of an identity preserves the corresponding connected component. Finally, the kernel of the linear map from the space of monomials to the vector space whose basis consists of profiles is generated by the differences of monomials with the same profile. Thus, the consequences of linear identities of lower degree are spanned precisely by the differences of monomials within the connected components.
\end{proof}

Let $M$ be a $3 \times 3$ matrix whose entries represent the number of occurrences of the nine possible pairs of external colors (including the output color). Permuting the rows and columns, as well as transposing the matrix, preserves the graph up to isomorphism. We will describe all matrices for which the corresponding graph is disconnected.

\begin{lemma}\label{cherry-classification}
Let $M$ be a matrix corresponding to an admissible list of length $N \ge 5$. The graph of this matrix is disconnected if and only if, up to permutations of rows and columns and transposition, $M$ is one of the following matrices:
\begin{equation}\label{eq:exceptions}
\begin{gathered}
\begin{pmatrix}0&0&1\\0&0&1\\1&1&r\end{pmatrix}\ (r\ge1, \text{ odd}),\quad
\begin{pmatrix}0&0&0\\0&0&2\\0&2&r\end{pmatrix}\ (r\ge2, \text{ even}),\\
\begin{pmatrix}0&0&0\\0&0&2\\2&2&0\end{pmatrix},\quad
\begin{pmatrix}0&0&2\\1&1&0\\1&1&0\end{pmatrix}.
\end{gathered}
\end{equation}
In each of these cases, the graph consists of exactly two connected components.
\end{lemma}
\begin{proof}
We consider the occurrences of colors as distinct labeled positions and denote by $ab$ a cherry formed by positions $a$ and $b$. Every vertex in the graph has a neighbor; since $N \ge 5$, any tree realizing a given cherry must contain at least two cherries.

Recall that the three multiplicities in each coordinate have the same parity. If $N$ is odd, any two disjoint cherries are adjacent, since contracting both results in a list with zero sum that has odd length. A pair that differs in both coordinates fails to be a cherry only if, in one of the coordinates, it uses the two colors of multiplicity one, while the third color has multiplicity $N-2$. If $N$ is even, any pair that differs in both coordinates is a cherry, because a single contraction results in a list of odd length. Two disjoint cherries are nonadjacent if and only if, in some coordinate, their four positions contain two colors twice each, while all other positions are occupied by the third color. In this coordinate, the color multiplicities are $(N-4, 2, 2)$.

Assume first that the graph is disconnected and that cherries from different connected components always intersect. Let $ab$ and $cd$ be adjacent cherries in one of the components. Any cherry in another component must belong to the set $\{ac, ad, bc, bd\}$. Since the second component also contains adjacent cherries, we may assume it contains $ac$ and $bd$. Every cherry in the first component intersects both $ac$ and $bd$, while every cherry outside this component intersects both $ab$ and $cd$. Thus, all cherries involve only four positions: $a, b, c, d$.

Let $S=\{a, b, c, d\}$, and choose a position $z$ that is not in $S$. No pair containing a position outside $S$ is a cherry. If $N$ is even, such a pair must necessarily share at least one coordinate. The same holds true for odd $N$: if, for a given coordinate, the color multiplicities are $(N-2, 1, 1)$, then both positions corresponding to the colors with multiplicity one must belong to $S$, because the disjoint cherries $ab$ and $cd$ contain two distinct colors each. Consequently, a pair that includes a position outside $S$ cannot be excluded by the contraction criterion when $N$ is odd.

Suppose that the position $z$ lies in cell $(3,3)$. Every position in the set $S$ lies either in the third row or in the third column, but none of them lies at their intersection, since every position in $S$ must belong to some cherry. Two disjoint cherries in $S$ require the presence of two positions in each of the two arms of the cross. Any other position not included in $S$ must share one coordinate with $z$ as well as with all positions in $S$. Consequently, it must also be located at cell $(3,3)$. We obtain:
\[
M=\begin{pmatrix}0&0&p\\0&0&q\\u&v&r\end{pmatrix},
\qquad p+q=u+v=2,\quad r=N-4.
\]
If $N$ is odd, the row and column sums are odd, which implies $p=q=u=v=1$. If $N$ is even, these sums are even; in this case, by permuting the rows and columns, we can obtain $p=u=0$ and $q=v=2$. This corresponds to the first two matrices in~\eqref{eq:exceptions}. In both cases, the only cherries connect a position in the horizontal arm of the cross to a position in the vertical arm. Each cherry is adjacent to its unique disjoint counterpart: contracting them leaves $r$ central positions and two new positions, and the resulting list is admissible. Indeed, when $N$ is odd, the total number of positions is odd, and when $N$ is even, both new positions have coordinates distinct from those of the central positions. Thus, the graph consists of two disjoint edges. This proves the statement for odd $N$, as well as for even $N$ in the case where the cherries from different connected components intersect.

Now, let $N \ge 8$ be even. Suppose that the disjoint cherries $ab$ and $cd$ belong to different connected components. Since they are not adjacent, we can assume that, with respect to the first coordinate, the four positions in the set $R = \{a, b, c, d\}$ take on two colors, each appearing twice, while all positions outside $R$ have a third color. The set $R$ is uniquely determined by this coordinate, given that $N - 4 \ge 4$. Each of the cherries $ab$ and $cd$ has a neighbor. The neighbor of the cherry $ab$ cannot have both positions outside $R$ (since their first-coordinate colors would then coincide), nor can it have both positions inside $R$ (as this would result in the first coordinate becoming constant after two contractions). By relabeling the positions within these two pairs, we can assume that $cx$ is a neighbor of $ab$ and $ay$ is a neighbor of $cd$, where $x, y \notin R$.

If $x \ne y$, then the cherries $cx$ and $ay$ are neither intersecting nor adjacent. Their union is not equal to $R$; therefore, contracting both simultaneously causes the second coordinate to become constant. In this coordinate, the four positions corresponding to two colors, each appearing twice, form a set $C = \{a, c, x, y\}$. Let us choose $z \notin R \cup C$ (this is possible, as this union contains six positions). The pair $az$ differs in both coordinates and is, therefore, a cherry. It does not intersect with either $cx$ or $cd$. The union of $az$ with either of these two cherries coincides with neither $R$ nor $C$, as it contains $z$ in both cases. Thus, $az$ is adjacent to both $cx$ and $cd$, which leads to a contradiction.

If $x=y$, choose an arbitrary position $z \notin R \cup \{x\}$. Since the second coordinates of elements $a$ and $b$ are distinct, at least one of the pairs $za$ or $zb$ is a cherry. This cherry does not intersect with $cx$ or $cd$; since the latter belong to different components, it cannot be adjacent to both simultaneously. The obstruction cannot be related to the first coordinate, as $z \notin R$. Consequently, the second coordinate has a multiplicity distribution of $(N-4, 2, 2)$, and the set $C$, consisting of the four positions corresponding to the two colors with multiplicity two, contains $z$. Since this holds for any $z \notin R \cup \{x\}$, at least $N-5 \ge 3$ positions in $C$ lie outside $R$. On the other hand, $C$ is the union of two disjoint cherries, each of which contains a position from $R$ (because the first coordinate is constant outside $R$). This is impossible. We have thus proven that cherries from different components intersect for any even $N \ge 8$. The reasoning above yields the second matrix from~\eqref{eq:exceptions}.

It remains to consider the case $N=6$. For each coordinate, the multiplicities, up to permutation, are $(4, 2, 0)$ or $(2, 2, 2)$. Any pair of positions that differs in both coordinates is a cherry. If a coordinate is of type $(4, 2, 0)$, then two disjoint cherries never result in a constant coordinate upon contraction. If, however, a coordinate is of type $(2, 2, 2)$, they result in a constant coordinate if and only if they use the same unordered pair of colors in that coordinate. We distinguish three cases.

Suppose both coordinates have multiplicities $(4, 2, 0)$. Then, up to a permutation of rows and columns, we obtain:
\[
M=\begin{pmatrix}0&0&0\\0&k&2-k\\0&2-k&2+k\end{pmatrix},
\qquad k=0,1,2.
\]
In this case, adjacency of cherries means that they are disjoint. For $k=0$, we obtain the second matrix from~\eqref{eq:exceptions} with $r=2$. For $k=1$, the cherry connecting the two off-diagonal positions is adjacent to each of the three other cherries; thus, the graph is connected. For $k=2$, the cherries connect two positions in one cell to four positions in the opposite cell. Any two cherries that share a position within the cell of size two have a common neighbor. The two resulting sets of cherries are connected by an edge between any two disjoint cherries; therefore, the graph is connected.

Now, suppose that one coordinate has multiplicities $(4, 2, 0)$ and the other has $(2, 2, 2)$. Up to transposition and permutations of rows and columns, there are two possible types of matrices (with individual positions indicated):
\[
\begin{pmatrix}0&0&0\\0&0&a,b\\c_1,c_2&d_1,d_2&0\end{pmatrix},
\qquad
\begin{pmatrix}0&0&0\\0&a&b\\c_1,c_2&d&e\end{pmatrix}.
\]
Here, the letters within a cell denote individual positions therein. In the first matrix, the cherries are of the form $ac_i, ad_i, bc_i, bd_i$ ($i=1, 2$). Two cherries are adjacent if and only if they use different positions from the set $\{a, b\}$, with one cherry containing $c_i$ and the other containing $d_j$. Thus, the graph splits into two components: one containing all cherries of the form $ac_i, bd_i$, and the other containing all cherries of the form $ad_i, bc_i$. This corresponds to the third matrix in~\eqref{eq:exceptions}. In the second matrix, the cycle
\[
ae,\ bc_1,\ ac_2,\ bd,\ ac_1,\ bc_2,\ ae
\]
covers all the cherries, so the graph is connected.

Finally, suppose that both coordinates have multiplicities $(2, 2, 2)$. The matrix defines a bipartite multigraph with three vertices in each part, where the degree of each vertex is two. Such a graph is a union of cycles and, consequently, consists of either three double edges, one double edge and a cycle of length four, or a single cycle of length six. The corresponding matrices are as follows:
\[
\begin{pmatrix}2&0&0\\0&2&0\\0&0&2\end{pmatrix},\quad
\begin{pmatrix}0&0&2\\1&1&0\\1&1&0\end{pmatrix},\quad
\begin{pmatrix}0&1&1\\1&0&1\\1&1&0\end{pmatrix}.
\]
For the diagonal matrix, let us denote the three cells as $A=\{a_1,a_2\}$, $B=\{b_1,b_2\}$, and $C=\{c_1,c_2\}$. Any two cherries of the form $a_i b_1$ and $a_i b_2$ share a common neighbor $a_{3-i}c_1$. The index $i$ of $a_i$ can be varied in a similar fashion. It follows that all cherries connecting the sets $A$ and $B$ belong to the same connected component. The same holds for each of the other pairs of cells, with adjacent cherries existing between any two such sets. The graph is connected.

For the second matrix, let us denote the positions as follows:
\[
\begin{pmatrix}0&0&e_1,e_2\\a&b&0\\c&d&0\end{pmatrix}.
\]
The cherries are $ad$ and $bc$, as well as $e_i x$, where $x \in \{a, b, c, d\}$ and $i \in \{1, 2\}$. The cherry $ad$ is adjacent to all $e_i b$ and $e_i c$, while the cherry $bc$ is adjacent to all $e_i a$ and $e_i d$. There are no edges between these two sets of vertices: disjoint cherries from different sets share the same unordered pair of colors in at least one coordinate. Thus, the graph consists of two connected components. This yields the fourth matrix in~\eqref{eq:exceptions}.

For the final matrix, let $a_i$ denote the position in cell $(i, i+1)$, and let $b_i$ denote the position in cell $(i+1, i)$, with indices taken modulo three. The cherries here are $a_i a_j$ and $b_i b_j$ (for $i \ne j$), as well as $a_i b_i$. The three cherries of the form $a_i b_i$ are pairwise adjacent. Each cherry $a_i a_j$ and each cherry $b_i b_j$ is adjacent to the cherry $a_k b_k$, where $k$ is the remaining index. Consequently, the graph is connected. This concludes the proof.
\end{proof}

\begin{theorem}\label{inv}
Two multilinear monomials in a free $\Iv$-algebra coincide if and only if the corresponding colors of all variables are the same. Moreover, $\Iv\circ\Iv=\Iv\otimes\Iv$, and for $n\ge2$, the following equality holds:
\begin{equation}\label{eq:invertive-dimension}
\dim\Iv(n)=\frac{3^n-(-1)^n}{4}-\mathbf 1_{n\text{ is odd}}.
\end{equation}
\end{theorem}
\begin{proof}
For a monomial corresponding to a single multiplication operation, its coloring is duplicated. In this case, the matrix is diagonal. Conversely, if the external profile is diagonal, then, according to the summation rule, the two coordinates of the color of each internal edge must coincide, which implies that every vertex is labeled with the symbol $\prec$. The operations of contraction and scaling preserve this property; consequently, the identities of lower degree used in Lemma~\ref{graph} are also identities for a single multiplication operation.

None of the matrices in~\eqref{eq:exceptions} can be transformed into a diagonal matrix by permutations of rows and columns. Thus, by Lemma~\ref{cherry-classification}, the graph corresponding to a diagonal profile is connected. The two monomials of degree two have distinct profiles, and the two aforementioned triples (along with all their permutations) allow for the identification of exactly six classes modulo the invertive identities of degree three. By applying induction and utilizing Lemma~\ref{graph}, the statement follows in every degree. For any $n\ge2$, any two basis monomials of degree $n$ determine an admissible list of pairs. Lemma~\ref{real} shows that they can be realized on the same tree, which proves the relation $\Iv\circ\Iv=\Iv\otimes\Iv$.

Let $b_n$ be the number of lists of $n$ nonzero colors whose sum is equal to $1$. Any list whose elements sum to a value other than $1$ can be uniquely extended by a nonzero color such that the sum becomes $1$. This leads to the recurrence relation $b_{n+1}=3^n-b_n$ with the initial condition $b_1=1$, from which we obtain $b_n=(3^n-(-1)^n)/4$. Since the output color is fixed at $1$, the only inadmissible list in this count is the one consisting entirely of ones; this case can only occur when $n$ is odd. Thus, the relation~\eqref{eq:invertive-dimension} is proved.
\end{proof}

Two multilinear term operations obtained from the multiplication $*$ on $\mathbb F_4$ coincide if and only if their coefficients for each variable are identical. Therefore, in the terminology of~\cite{HL}, the quantity $\dim\Iv(n)$ represents the associative-commutative spectrum of this operation in arity $n$.

\begin{theorem}\label{invbasis}
An irredundant system of binomial defining identities for $\Iv\circ\Iv$ is given as follows. For degree three, we take two invertive identities for each of the operations. For even $n\ge4$, we take the first matrix from~\eqref{eq:exceptions}, and for odd $n\ge5$, the second matrix; in both cases, we set $r=n-3$. For degree five, we also include the last two matrices. We apply all possible permutations of rows and columns, as well as transposition, while retaining each resulting matrix with positive $(1,1)$-entry exactly once. Within this entry, we designate one occurrence as the output.

For each of these matrices, we select one monomial from each of the two connected components of the corresponding graph and set them equal to each other. Up to permutations of the input variables, this yields five identities for each even degree $n \ge 4$, twenty-nine identities for degree five, and twelve identities for each odd degree $n \ge 7$.
\end{theorem}

To obtain explicit representatives, we label the output by $0$ and the inputs by $1, \ldots, n$, following their order in the rows of the matrix. In each component, we contract the lexicographically first cherry, while preserving the relative order of the remaining positions and placing their sum at the end. We continue this process by selecting the first pair whose contraction results in an admissible list. Once three positions remain, we join them at a single vertex, expand the contractions, and write down the monomial corresponding to the chosen output. For degree four, this yields:
$$(b \prec (a \succ d)) \succ c= (b \succ (a \prec c)) \prec d,\;\;\;b \prec ((c \prec d) \succ a)= c \succ ((b \succ d) \prec a),$$
$$c \succ (b \prec (d \succ a))= ((a \prec c) \succ b) \prec d,\;\;\;c \prec (a \succ (d \prec b))= ((b \succ c) \prec a) \succ d,$$
$$(d \succ b) \prec (a \succ c)=(d \prec a) \succ (b \prec c).$$
\begin{proof}
According to Lemma~\ref{cherry-classification}, the matrices provided in the statement encompass all disconnected profiles. By virtue of Lemma~\ref{graph}, no new identities are required for connected profiles, whereas for profiles consisting of two connected components, a single identity linking these components is necessary. For a fixed color pair of the output edge, the matrices distinguish the $S_n$-orbits of profiles. An identity associated with one orbit cannot link components that belong to a different orbit. Taken together with the four independent cubic laws from Theorem~\ref{classification}, this proves the completeness and binomial irredundancy of the system of identities. For each degree $n \ge 4$, there exist disconnected profiles; consequently, the ideal of relations cannot be generated by elements of bounded degree.

When $n$ is even, the occupied cells form a cross. There are five possible choices for the center of such a cross such that the output lies within it. When $n$ is odd, one can select a corner cell of a $2 \times 2$ rectangle along with its two adjacent cells. The corner is uniquely determined by the three occupied cells, even in the case $n=5$, when their multiplicities are equal. In total, there are $9 \cdot 4 = 36$ such arrangements, $36 \cdot 3 / 9 = 12$ of which contain the output. For the two additional matrices in the case $n=5$, the numbers of distinct transforms with three and five occupied cells are 36 and 9, respectively, yielding an additional $12 + 5 = 17$ identities.

We also calculate the dimension of the space of new relations of degree $n$, taken modulo the consequences of all relations of lower degrees. Each labeled disconnected profile contributes one dimension, as its graph consists of two connected components. For a fixed matrix $M$ in which the output is located in cell $(1,1)$, the number of ways to distribute the input variables among the cells is given by
\[
\frac{n!}{(M_{11}-1)!\prod_{(i,j)\ne(1,1)}M_{ij}!}.
\]
An equivalent approach is to distribute $n+1$ labels (including the output) and then divide the result by nine to fix the color pair of the output edge. In the family corresponding to even $n$, there are nine possible placements, and the multiplicity in the central cell is $n-3$; thus, the contribution of this family is $(n+1)!/(n-3)!$.

The odd family has $36$ placements with multiplicities $2,2,n-3$, giving $36(n+1)!/(9(2!)^2(n-3)!)$, the same number. In degree five the extra patterns give $36\cdot6!/(9(2!)^3)+9\cdot6!/(9\cdot2!)=720$. Thus the dimensions are $12,120,1080$ in degrees $3,4,5$, and $(n+1)n(n-1)(n-2)$ for $n\ge6$.
\end{proof}

We now describe the $S_n$-module structure of the spaces of new
relations considered above. Let $I$ be the ideal of relations of
$\Iv\circ\Iv$ in the free operad generated by $\prec$ and $\succ$,
and let $I_{<n}$ be the ideal generated by all relations of degree
less than $n$. Denote
\[
R_n=I(n)/I_{<n}(n).
\]

For a profile $\pi$ with a disconnected graph, let $G_\pi$ be
its stabilizer in $S_n$. The action of $G_\pi$ on the two connected
components defines a one-dimensional representation $\chi_\pi$,
taking the value $1$ on permutations preserving the components
and $-1$ on those interchanging them.

By Lemmas~\ref{graph} and~\ref{cherry-classification}, each profile
with a disconnected graph contributes a one-dimensional subspace
to $R_n$ on which its stabilizer acts by $\chi_\pi$. Hence
\[
R_n\simeq
\bigoplus_{\pi}\operatorname{Ind}_{G_\pi}^{S_n}\chi_\pi,
\]
where the sum is taken over representatives of the $S_n$-orbits
of profiles with disconnected graphs.

In the following formulas, the symmetric groups act on disjoint
sets of input variables and fix the remaining variables.
Set $S_0$ as the trivial group.

\begin{theorem}\label{thm:inv-module}
For even $n\ge4$,
\[
R_n\simeq
\operatorname{Ind}_{S_{n-4}}^{S_n}\mathbf 1
\oplus
\left(
\operatorname{Ind}_{S_{n-3}}^{S_n}\mathbf 1
\right)^{\oplus4}.
\]
Moreover, the minimum number of new defining identities in each
even degree is five, even if arbitrary linear combinations
of monomials are allowed.

For odd $n\ge7$,
\[
\begin{aligned}
R_n\simeq{}&
\left(
\operatorname{Ind}_{S_{n-4}\times S_2\times S_2}^{S_n}
(\mathbf 1\boxtimes\operatorname{sgn}
\boxtimes\operatorname{sgn})
\right)^{\oplus4}\\
&\oplus
\left(
\operatorname{Ind}_{S_{n-3}\times S_2}^{S_n}
(\mathbf 1\boxtimes\operatorname{sgn})
\right)^{\oplus8}.
\end{aligned}
\]
\end{theorem}

\begin{proof}
For even $n$, consider the first matrix
from~\eqref{eq:exceptions}. Among the five possible arrangements
described in the proof of Theorem~\ref{invbasis}, one has the
output at the center of the cross and the other four have
the output outside the center. The stabilizers are $S_{n-4}$
and $S_{n-3}$, respectively, acting by permutations of the
central inputs. Since none of these inputs belongs to a cherry,
both connected components are fixed. This gives the first
decomposition.

Each of the five summands contains one copy of the trivial
$S_n$-module, so
\[
\dim R_n^{S_n}=5.
\]
If $R_n$ is generated by $m$ elements as an $S_n$-module,
their averages over $S_n$ span the invariant subspace.
Hence $m\ge5$, and the five identities from
Theorem~\ref{invbasis} attain this bound.

For odd $n\ge7$, consider the second matrix
from~\eqref{eq:exceptions}. Interchanging the two positions
in either cell of multiplicity two interchanges the connected
components, whereas permutations of the central positions
fix both components.

Among the twelve possible arrangements, four have the output in the central cell: there are two choices for each of the other occupied cells. The stabilizer is $S_{n-4}\times S_2\times S_2$, with the trivial action on the first factor and the sign action on each of the other two factors.

In the remaining eight cases, the output lies in a cell of multiplicity two. The stabilizer is $S_{n-3}\times S_2$, with the trivial action on the first factor and the sign action on the second. This gives the second decomposition.
\end{proof}

By Frobenius reciprocity, the latter decomposition also implies
that $R_n^{S_n}=0$ for odd $n\ge7$.


\begin{thebibliography}{99}

\bibitem{AKS}
H.~Abdelwahab, I.~Kaygorodov, B.~Sartayev,
\href{https://doi.org/10.1007/s12215-025-01261-1}{Shift associative algebras},
Rend. Circ. Mat. Palermo (2) \textbf{74} (2025), article 145.

\bibitem{AA}
M.~H.~Albert, M.~D.~Atkinson,
\href{https://doi.org/10.1016/j.disc.2005.06.016}{Simple permutations and pattern restricted permutations},
Discrete Math. \textbf{300} (2005), 1--15.

\bibitem{AAV}
M.~H.~Albert, M.~D.~Atkinson, V.~Vatter,
\href{https://doi.org/10.1112/blms/bdr022}{Subclasses of the separable permutations},
Bull. Lond. Math. Soc. \textbf{43} (2011), 859--870.

\bibitem{AK}
T.~Anderson, E.~Kleinfeld,
\href{https://doi.org/10.4153/CJM-1976-037-2}{A classification of 2-varieties},
Canad. J. Math. \textbf{28} (1976), 348--364.

\bibitem{Bassino}
F.~Bassino, M.~Bouvel, V.~F\'eray, L.~Gerin, A.~Pierrot,
\href{https://arxiv.org/abs/1602.04960}{The Brownian limit of separable permutations},
Ann. Probab. \textbf{46} (2018), 2134--2189.

\bibitem{BBL}
P.~Bose, J.~F.~Buss, A.~Lubiw,
\href{https://www.sciencedirect.com/science/article/pii/S0020019097002093}{Pattern matching for permutations},
Inform. Process. Lett. \textbf{65} (1998), 277--283.

\bibitem{BD}
M.~Bremner, V.~Dotsenko,
\href{https://doi.org/10.4153/CJM-2017-018-3}{Classification of regular parametrized one-relation operads},
Canad. J. Math. \textbf{69} (2017), 992--1035.

\bibitem{BM}
M.~Bremner, S.~Madariaga,
\href{https://doi.org/10.1007/s00233-015-9711-7}{Permutation of elements in double semigroups},
Semigroup Forum \textbf{92} (2016), 335--360.

\bibitem{CRZ}
B.~J.~Cooper, E.~S.~Rowland, D.~Zeilberger,
\href{https://doi.org/10.1016/j.aam.2011.11.002}{Toward a language theoretic proof of the four color theorem},
Adv. Appl. Math. \textbf{48} (2012), 414--431.

\bibitem{DMS}
A.~B.~Dauletiyarova, A.~Makhlouf, B.~K.~Sartayev,
\href{https://doi.org/10.46298/cm.17559}{Varieties of initial dialgebras and some of their Koszul dual operads},
Commun. Math. \textbf{35} (2027), no.~2.

\bibitem{DSNov}
A.~B.~Dauletiyarova, B.~K.~Sartayev,
\href{https://doi.org/10.1142/S0219498825502925}{Basis of the free noncommutative Novikov algebra},
J. Algebra Appl. \textbf{24} (2025), no.~12, article 2550292.

\bibitem{Dots}
V.~Dotsenko,
\href{https://doi.org/10.2140/ant.2009.3.567}{Compatible associative products and trees},
Algebra Number Theory \textbf{3} (2009), 567--586.

\bibitem{DGK}
V.~Dotsenko, V.~Yu.~Gubarev, P.~S.~Kolesnikov,
\href{https://arxiv.org/abs/2612.22694}
{Are Manin white products of quadratic operads quadratic?},
arXiv:2612.22694 (2026).

\bibitem{Dr}
V.~Drensky,
\href{https://arxiv.org/abs/1706.04279}{Varieties of bicommutative algebras},
Serdica Math. J. \textbf{45} (2019), 167--188.

\bibitem{DZ}
V.~Drensky, B.~K.~Zhakhayev,
\href{https://arxiv.org/abs/1706.02529}{Noetherianity and Specht problem for varieties of bicommutative algebras},
J. Algebra \textbf{499} (2018), 570--582.

\bibitem{DIT}
A.~S.~Dzhumadil'daev, N.~A.~Ismailov, K.~M.~Tulenbaev,
\href{https://www.math.bas.bg/serdica/2011/2011-025-044.pdf}{Free bicommutative algebras},
Serdica Math. J. \textbf{37} (2011), 25--44.

\bibitem{DT}
A.~S.~Dzhumadil'daev, K.~M.~Tulenbaev,
\href{https://doi.org/10.1070/RM2003v058n06ABEH000681}{Bicommutative algebras},
Russian Math. Surveys \textbf{58} (2003), 1196--1197.

\bibitem{GK}
V.~Ginzburg, M.~Kapranov,
\href{https://doi.org/10.1215/S0012-7094-94-07608-4}{Koszul duality for operads},
Duke Math. J. \textbf{76} (1994), 203--272.

\bibitem{GubK}
V.~Yu.~Gubarev, P.~S.~Kolesnikov,
\href{https://arxiv.org/abs/1204.0894}{On the computation of Manin products for operads},
arXiv:1204.0894 (2012).

\bibitem{GubTrees}
V.~Yu.~Gubarev, P.~S.~Kolesnikov,
\href{https://arxiv.org/abs/1401.3534}{Operads of decorated trees and their duals},
Comment. Math. Univ. Carolin. \textbf{55} (2014), 421--445.

\bibitem{HJM}
I.~R.~Hentzel, D.~P.~Jacobs, S.~V.~Muddana,
\href{https://www.sciencedirect.com/science/article/pii/S0747717183710473}{Experimenting with the identity $(xy)z=y(zx)$},
J. Symbolic Comput. \textbf{16} (1993), 289--293.

\bibitem{HL}
J.~Huang, E.~Lehtonen,
\href{https://doi.org/10.1016/j.disc.2023.113535}{The associative-commutative spectrum of a binary operation},
Discrete Math. \textbf{346} (2023), 113535.

\bibitem{Kazim}
M.~A.~Kazim, Md.~Naseeruddin,
\href{https://purl.pt/2811/1/j-5293-b-vol36-fasc1-art7_PDF/j-5293-b-vol36-fasc1-art7_PDF_01-B-R0300/j-5293-b-vol36-fasc1-art7_0000_capa1-47_t01-B-R0300.pdf}{On almost semigroups},
Portugal. Math. \textbf{36} (1977), 41--47.

\bibitem{K}
P.~Kolesnikov,
\href{https://arxiv.org/abs/1711.03696}{Self-dual binary quadratic operads},
Sib. Elektron. Mat. Izv. \textbf{14} (2017), 1299--1306.

\bibitem{Dong}
P.~S.~Kolesnikov, B.~K.~Sartayev,
\href{https://doi.org/10.1016/j.jalgebra.2025.11.025}{On the Dong property for a binary quadratic operad},
J. Algebra \textbf{691} (2026), 428--452.

\bibitem{KS}
P.~Kolesnikov, B.~Sartayev,
\href{https://arxiv.org/abs/2610.01798}{The weight criterion, Dong property, and Manin products of operads},
arXiv:2610.01798 (2026).

\bibitem{KSO}
P.~S.~Kolesnikov, B.~Sartayev, A.~Orazgaliev,
\href{https://arxiv.org/abs/1903.02238}{Gelfand--Dorfman algebras, derived identities, and the Manin product of operads},
J. Algebra \textbf{539} (2019), 260--284.

\bibitem{KSMalcev}
A.~Kunanbayev, B.~K.~Sartayev,
\href{https://doi.org/10.1142/S1793557126500695}{Malcev classification for the variety of associative algebras},
Asian-Eur. J. Math. (2026), article 2650069.

\bibitem{LW}
E.~Lehtonen, T.~Waldhauser,
\href{https://arxiv.org/abs/2310.09184}{Associativity conditions for linear quasigroups and equivalence relations on binary trees},
arXiv:2310.09184 (2023).

\bibitem{LR}
J.-L.~Loday, M.~Ronco,
\href{https://arxiv.org/abs/math/0405330}{On the structure of cofree Hopf algebras},
J. Reine Angew. Math. \textbf{592} (2006), 123--155.

\bibitem{LV}
J.-L.~Loday, B.~Vallette,
\href{https://doi.org/10.1007/978-3-642-30362-3}{Algebraic operads},
Grundlehren der mathematischen Wissenschaften, vol.~346, Springer, Heidelberg, 2012.

\bibitem{Manin}
Yu.~I.~Manin,
\href{https://doi.org/10.1007/978-3-319-97987-8}{Quantum groups and noncommutative geometry},
Centre de recherches math\'ematiques, Universit\'e de Montr\'eal, 1988. Second edition, Springer, Cham, 2018.

\bibitem{MV}
Yu.~I.~Manin, B.~Vallette,
\href{https://arxiv.org/abs/1902.03778}{Monoidal structures on the categories of quadratic data},
Doc. Math. \textbf{25} (2020), 1727--1786.

\bibitem{MR}
M.~Markl, E.~Remm,
\href{https://arxiv.org/abs/math/0412206}{Algebras with one operation including Poisson and other Lie-admissible algebras},
J. Algebra \textbf{299} (2006), 171--189.

\bibitem{MSPerm}
F.~A.~Mashurov, B.~K.~Sartayev,
\href{https://doi.org/10.1007/s40840-026-02200-8}{Identities in differential Perm algebras},
Bull. Malays. Math. Sci. Soc. \textbf{49} (2026), no.~5, article 200.

\bibitem{PV}
J.~D.~Phillips, P.~Vojt\v{e}chovsk\'y,
\href{https://doi.org/10.1016/j.jsc.2005.02.003}{Linear groupoids and the associated wreath products},
J. Symbolic Comput. \textbf{40} (2005), 1106--1125.

\bibitem{PS}
P.~V.~Proti\'c, N.~Stevanovi\'c,
\href{https://www.math.md/files/qrs/v11-n1/v11-n1-\%28pp95-101\%29.pdf}{Abel-Grassmann's bands},
Quasigroups Related Systems \textbf{11} (2004), 95--101.

\bibitem{Remm}
E.~Remm,
\href{https://doi.org/10.1142/S0219498826500805}{Anti-associative algebras},
J. Algebra Appl. \textbf{25} (2026), article 2650080.

\bibitem{S}
B.~K.~Sartayev, A.~Ydyrys,
\href{https://doi.org/10.1109/ICECCO58239.2023.10147149}{Free products of operads and Gr\"obner base of some operads},
in: 2023 17th International Conference on Electronics Computer and Computation (ICECCO), IEEE, 2023, 1--6.

\bibitem{SK}
B.~Sartayev, P.~Kolesnikov,
\href{https://doi.org/10.1007/s40879-023-00632-1}{Noncommutative Novikov algebras},
Eur. J. Math. \textbf{9} (2023), article 35.

\bibitem{Stroh}
H.~Strohmayer,
\href{https://arxiv.org/abs/0706.2196}{Operads of compatible structures and weighted partitions},
J. Pure Appl. Algebra \textbf{212} (2008), 2522--2534.

\bibitem{Uch}
K.~Uchino,
\href{https://arxiv.org/abs/0904.1961}{Derived bracket construction and Manin products},
Lett. Math. Phys. \textbf{93} (2010), 37--53.

\bibitem{Val}
B.~Vallette,
\href{https://arxiv.org/abs/math/0609002}{Manin products, Koszul duality, Loday algebras and Deligne conjecture},
J. Reine Angew. Math. \textbf{620} (2008), 105--164.

\bibitem{Zus}
P.~Zusmanovich,
\href{https://doi.org/10.1016/j.laa.2016.12.029}{Special and exceptional mock-Lie algebras},
Linear Algebra Appl. \textbf{518} (2017), 79--96.


\end{thebibliography}
\end{document}